\documentclass[11pt,letterpaper,oneside]{article}
\usepackage[T1]{fontenc}
\usepackage{lmodern,amssymb,mathtools,amsthm,microtype}
\usepackage[letterpaper,textwidth=6.20in,textheight=8.73in,centering,
            headheight=14pt,headsep=17pt,footskip=29pt]{geometry}
\usepackage{fancyhdr}
\usepackage[unicode,hidelinks,bookmarksnumbered,bookmarksdepth=2]{hyperref}
\hypersetup{pdfauthor={Fei Han and Kefeng Liu},pdftitle={Double complexes and elliptic classes of K-equivalent compact complex manifolds},
  pdfsubject={Complex geometry and birational invariants},pdfdisplaydoctitle=true}
\fancypagestyle{opening}{\fancyhf{}%
  \fancyfoot[C]{\small\thepage}}
\newtheorem{mainthm}{Theorem}

\theoremstyle{definition}
\newtheorem*{orbitnote}{A cycle of branches}
\theoremstyle{plain}
\newtheorem{proposition}{Proposition}[section]
\newtheorem{theorem}[proposition]{Theorem}
\newtheorem{lemma}[proposition]{Lemma}
\newtheorem{corollary}[proposition]{Corollary}
\theoremstyle{definition}
\newtheorem{example}[proposition]{Example}
\newtheorem{remark}[proposition]{Remark}
\DeclareMathOperator{\Ell}{Ell}
\newcommand{\C}{\mathbb C}
\newcommand{\Q}{\mathbb Q}
\newcommand{\Z}{\mathbb Z}
\newcommand{\PP}{\mathbb P}
\newcommand{\cA}{\mathcal A}
\newcommand{\cO}{\mathcal O}
\newcommand{\cI}{\mathcal I}
\newcommand{\db}{\bar\partial}
\newcommand{\Fr}{Fr\"olicher}
\newcommand{\EL}{\mathcal E\ell}
\newcommand{\st}{\mathrm{st}}
\newcommand{\rapid}{\mathfrak s}
\DeclareMathOperator{\Bl}{Bl}
\DeclareMathOperator{\rk}{rk}
\DeclareMathOperator{\ch}{ch}
\DeclareMathOperator{\Td}{Td}
\DeclareMathOperator{\End}{End}
\DeclareMathOperator{\CH}{CH}
\DeclareMathOperator{\Sym}{Sym}
\newcommand{\cM}{\mathcal M}
\newcommand{\cV}{\mathcal V}
\newcommand{\wt}{\widetilde}
\numberwithin{equation}{section}
\begin{document}
\thispagestyle{opening}
\pdfbookmark[0]{Double complexes and elliptic classes}{title}
\begin{center}
{\LARGE\bfseries Double complexes and elliptic classes of\\[4pt]
\(K\)-equivalent compact complex manifolds\par}
\medskip
{\large\scshape Fei Han and Kefeng Liu\par}
\end{center}
\smallskip
\begin{abstract}
Let \(X\) and \(Y\) be compact complex manifolds whose canonical
bundles have isomorphic pullbacks to a common modification. We prove
that the double complexes of smooth forms on \(X\) and \(Y\) are
isomorphic as double complexes of Fr\'echet spaces. In particular,
the ranks of the differentials in their \Fr{} spectral sequences
agree in every bidegree. The discrepancy factors which enter the
proof occur also in the constant Fourier coefficient of the elliptic
class. We establish a change of variables formula for this class and
an elliptic McKay formula for finite quotients in the complex analytic
category. As an application, we express the family elliptic indices of
the relative Douady spaces of points on a family of compact complex
surfaces in terms of the index of the original family. For smooth
projective families we obtain the corresponding identities in rational
algebraic \(K\)-theory.
\end{abstract}

\noindent{\small\textit{MSC 2020.}
Primary 32J18, 32C35, 14E05, 14C40. Secondary 58J20, 19E08.\par}
\noindent{\small\textit{Keywords.} \(K\)-equivalence, double complex,
\Fr{} spectral sequence, zigzag, elliptic genus, family index,
symmetric power.\par}

\begingroup\small
\makeatletter
\renewcommand*\l@section{\@dottedtocline{1}{0em}{1.75em}}
\makeatother
\setcounter{tocdepth}{1}
\setlength{\parskip}{4pt}
\renewcommand{\contentsname}{Contents}
\normalsize
\tableofcontents
\endgroup
\clearpage
\section{Introduction}\label{sec:theorem}

Let \(X\) and \(Y\) be connected compact complex manifolds. Recall
that \(X\) and \(Y\) are \(K\)-equivalent if there is a common
modification \(X\xleftarrow{f}W\xrightarrow{g}Y\), with \(W\) smooth,
such that
\begin{equation}\label{eq:canonical}
                         f^*K_X\simeq g^*K_Y
\end{equation}
as holomorphic line bundles. Here a modification is a proper
bimeromorphic holomorphic map. By Lemma~\ref{l:jac} it suffices to
assume that the two bundles have isomorphic \(m\)-th powers for some
positive integer \(m\).

For smooth projective varieties, the equality of the Hodge numbers
of \(K\)-equivalent varieties follows from Batyrev's theory of stringy
Hodge numbers \cite{bat}. On a compact complex manifold the Dolbeault
groups are the first page of the \Fr{} spectral sequence
\[
 E_1^{p,q}(X)=H^q(X,\Omega_X^p)\ \Longrightarrow\
 H^{p+q}_{\rm dR}(X;\C).
\]
In general the differentials of this spectral sequence need not vanish.
It is therefore natural to ask to what extent the spectral sequence
itself is determined by the \(K\)-equivalence class of \(X\).

For example, the rank of the exterior derivative on holomorphic
one-forms is already a bimeromorphic invariant. The situation is
different for the differential
\[
 d_1^{2,1}:H^1(X,\Omega_X^2)\longrightarrow H^1(X,\Omega_X^3).
\]
Blowing up a smooth centre of codimension two adds to its rank the
rank of the exterior derivative on holomorphic one-forms of the centre
\cite{stelbl,stel}. This contribution can be nonzero, as one sees by
taking the centre to be the Iwasawa manifold. Our first result answers
the question simultaneously for all the differentials.

Denote by \(\cA_X=(\cA^{p,q}(X),\partial,\db)\) the double complex of
smooth complex-valued forms on \(X\), endowed with the \(C^\infty\)
topology.
\begin{mainthm}\label{th:main}
If \(X\) and \(Y\) are \(K\)-equivalent compact complex manifolds,
then \(\cA_X\cong\cA_Y\) as double complexes of Fr\'echet spaces.
\end{mainthm}

The isomorphism in Theorem~\ref{th:main} is complex linear and commutes
with \(\partial\) and \(\db\). It depends on choices of splittings and
is not asserted to preserve wedge products. It induces isomorphisms on
Bott--Chern and Aeppli cohomology and preserves both filtrations on
complex de Rham cohomology. In particular,
\begin{equation}\label{eq:rank}
  \rk d_{r,X}^{p,q}=\rk d_{r,Y}^{p,q}\qquad(r\ge1),
\end{equation}
and \(X\) satisfies the \(\partial\db\)-lemma if and only if \(Y\)
does. The theorem applies, in particular, to any two bimeromorphic
compact complex manifolds with torsion canonical bundles. Indeed, on
a resolution of the graph, the two pullbacks become trivial after
raising them to a common positive power. Lemma~\ref{l:jac} then gives
\eqref{eq:canonical}.

To explain the proof, put \(H(M)=\sum_{p,q}h_{\db}^{p,q}(M)u^pv^q\)
and \(t=uv\). If \(\wt S\) is the blowup of a surface \(S\) at a point,
the exceptional curve \(E\) contributes \(t\) to \(H(\wt S)\). Since
\(H(E)=1+t\), we may write the blowup formula in the form
\[
 H(\wt S)+\left(\frac{1}{1+t}-1\right)H(E)=H(S).
\]
For a modification with several exceptional divisors one has to include
their intersections. A component of discrepancy \(a\) contributes the
factor \(w_a(t)-1\), where
\[
                     w_a(t)=\frac{t-1}{t^{a+1}-1}.
\]
The point of this expression is that it applies equally well to the
multiplicity of any given zigzag in the double complex, provided one
records its diagonal translates by powers of \(t\). Stelzig's blowup
formula \cite{stelbl,stel} and weak factorization \cite{akmw} then give
equality of all zigzag multiplicities. To pass to the smooth topology
we use the Green operator of the Bott--Chern Laplacian to split off the
squares continuously.

\medskip

The same factors \(w_a\) occur in a second question concerning
\(K\)-equivalence. They describe the constant Fourier coefficient of
the elliptic class of a pair. To formulate the change of variables
formula for the full class, let \(\theta(v)=\theta_1(v,\tau)\) be the
odd Jacobi theta function, \(q=e^{2\pi i\tau}\), \(y=e^{2\pi iz}\),
and let \(\cM\) be the field of meromorphic functions on
\(\C\times\mathbb H\). Put
\[
 Q_z(x)=x\frac{\theta(x/(2\pi i)-z)}{\theta(x/(2\pi i))},\qquad
 B_a(x)=\frac{\theta(x/(2\pi i)-(1+a)z)\,\theta(-z)}
              {\theta(x/(2\pi i)-z)\,\theta(-(1+a)z)} .
\]
For a simple normal crossings divisor \(D=\sum_i a_iD_i\) on a
compact complex manifold \(M\), with \(a_i\in\Q\) and \(a_i>-1\),
write \(d_i=c_1(\cO_M(D_i))\). In terms of the Chern roots \(x_j\) of
\(TM\), the elliptic class and its degree are
\[
 \EL(M,D)=\prod_jQ_z(x_j)\prod_iB_{a_i}(d_i)\cap[M],
 \qquad \Ell(M,D)=\int_M\prod_jQ_z(x_j)\prod_iB_{a_i}(d_i).
\]
We use discrepancy coefficients throughout. Thus a pair with effective
boundary \(\Delta\) has class \(\EL(M,-\Delta)\). We omit the second
argument when the divisor is zero.

Let \(\Delta_X,\Delta_Y\) be simple normal crossings boundaries with
rational coefficients in \([0,1)\). Denote by \(R_f\) the zero divisor
of the Jacobian determinant of \(f\), and similarly for \(g\). The
condition on the common modification is now an equality of divisors
\begin{equation}\label{eq:log}
              R_f-f^*\Delta_X=R_g-g^*\Delta_Y .
\end{equation}
For zero boundaries this is equivalent to \eqref{eq:canonical}.
Example~\ref{e:line} explains why linear equivalence of the log
canonical divisors would not suffice.

\begin{mainthm}\label{th:relative}
Let \((X,\Delta_X),(Y,\Delta_Y)\) be as above, with a common
modification satisfying \eqref{eq:log}. If \(p:X\to B\) and
\(p':Y\to B\) are holomorphic maps to a complex space with \(pf=p'g\),
then
\[
 p_*\EL(X,-\Delta_X)=p'_*\EL(Y,-\Delta_Y)
                   \quad\text{in }H_*(B;\C)\otimes_\C\cM .
\]
\end{mainthm}

Over a point Theorem~\ref{th:relative} gives the equality of the
elliptic genera. More generally one may pair both sides with any class
on \(B\). The algebraic change of variables formulas were obtained by
Borisov and Libgober \cite{blsing,bl} and Wang \cite[Thm.~C]{wang}.
Our proof uses circle localization on the deformation to the normal
cone. The contribution of the centre is the sum of the residues of a
meromorphic differential on the elliptic curve. At \(q=0\), adjunction
recovers precisely the weights used in the proof of Theorem~\ref{th:main}
(see \eqref{eq:cusp} and \eqref{eq:zigcusp}).

\medskip

One reason for retaining the class on \(B\) is that it determines a
family index rationally. Let \(p:X\to B\) be a proper holomorphic
submersion of relative dimension \(d\), and put \(T=T_{X/B}\).
For a bundle \(V\) write \(\Lambda_t V=\sum_jt^j\Lambda^j V\) and
\(\sigma_t V=\sum_jt^j\Sym^j V\). Put
\(A_s(V;t)=\Lambda_{-st}V\otimes\sigma_t V\).
If \(p_!\) denotes the index of the vertical Dolbeault operator, set
\begin{equation}\label{eq:familyK}
\begin{aligned}
 \cV(T)&=y^{-d/2}\Lambda_{-y}T^\vee
 \bigotimes_{k\ge1}\bigl(A_y(T^\vee;q^k)\otimes A_{y^{-1}}(T;q^k)\bigr),\\
 \cI(X/B)&=p_!\cV(T)\in K^0_{\mathrm{top}}(B)[y^{\pm1/2}][[q]] .
\end{aligned}
\end{equation}
The infinite products are formal in \(q\), and the index is taken
coefficientwise. By the families index theorem
of Atiyah and Singer \cite{as}, Theorem~\ref{th:relative} has the
following consequence.

\begin{mainthm}\label{th:top}
Let \(p_i:X_i\to B\) be proper holomorphic submersions
between compact complex manifolds. If their total spaces satisfy
\eqref{eq:canonical} on a common modification over \(B\), then
\[
    \cI(X_1/B)=\cI(X_2/B)
       \quad\text{coefficientwise in }K^0_{\mathrm{top}}(B)\otimes\Q.
\]
\end{mainthm}

Suppose next that a finite group \(G\) acts effectively and
holomorphically on \(X\) over \(B\). A finite quotient introduces
contributions from the fixed manifolds which are absent from the
ordinary index. For \(h\in G\) write \(p_h=p|_{X^h}\) and decompose
\(T|_{X^h}=\bigoplus_{0\le\beta<1}V_\beta\), where \(h\) acts on
\(V_\beta\) by \(e^{2\pi i\beta}\). Put
\(a_h=\sum_\beta\beta\,\rk V_\beta\) on each component. With
\(V_0=T_{X^h/B}\), set
\begin{equation}\label{eq:twisted}
\begin{aligned}
 \cV_h={}&y^{a_h-d/2}\Lambda_{-y}V_0^\vee
 \bigotimes_{k\ge1}\bigl(A_y(V_0^\vee;q^k)\otimes A_{y^{-1}}(V_0;q^k)\bigr)\\
 &{}\otimes\bigotimes_{\substack{0<\beta<1\\ k\ge1}}
 \bigl(A_y(V_\beta^\vee;q^{k-1+\beta})\otimes A_{y^{-1}}(V_\beta;q^{k-\beta})\bigr).
\end{aligned}
\end{equation}
The orbifold family index is
\begin{equation}\label{eq:family}
 \cI_G(X/B)=\sum_{[h]}\bigl((p_h)_!\cV_h\bigr)^{C_G(h)} .
\end{equation}
The sum runs over conjugacy classes and the superscript denotes the
invariant part of the equivariant index under the centralizer of \(h\).
For \(2|G|\mid N\) the series in each summand is defined using
\(q^{1/N}\) and \(y^{1/N}\). Taking invariants leaves only integral
powers of \(q\), as we verify in Section~\ref{sec:quot}. For the
trivial group we recover \eqref{eq:familyK}.

Write \(\pi:X\to Y=X/G\). The ramification formula associates to the
quotient the boundary \(\Gamma=\sum_A(1-1/e_A)A\), where \(e_A\) is
the generic ramification index over the prime divisor \(A\).
On a log resolution \(\rho:W\to Y\) the discrepancy divisor is
\(D_\rho=K_W-\rho^*(K_Y+\Gamma)\), computed using local frames of
a Cartier multiple. Two quotient pairs are called log \(K\)-equivalent
over \(B\) if their discrepancy divisors coincide on a common log
resolution and the two resulting maps to \(B\) agree.

\begin{mainthm}\label{th:quotient}
Let \(X_i\to B\) be surjective holomorphic submersions of connected
compact complex manifolds with effective actions of finite groups
\(G_i\) over \(B\). If their quotient pairs are log \(K\)-equivalent
over \(B\), then
\[
 \cI_{G_1}(X_1/B)=\cI_{G_2}(X_2/B)
          \quad\text{coefficientwise in }K^0_{\mathrm{top}}(B)\otimes\Q .
\]
\end{mainthm}

The proof of Theorem~\ref{th:quotient} uses an analytic version of the
elliptic McKay correspondence of Borisov and Libgober \cite{bl}.
It is essential here to compare homology classes on the quotient,
since equality of their degrees alone would give no information about
the higher components of the Chern character of the family index.

We apply this comparison to the symmetric group acting on a fibre
power of a family of surfaces. The two sides then admit quite different
descriptions. The conjugacy classes give the partitions of \(n\), while
the relative Hilbert--Chow map gives a crepant resolution of the
symmetric product. We extend the symmetric powers to virtual bundles
by \(\sigma_t(E-F)=\sigma_t(E)/\sigma_t(F)\) and put \(S_B^{[0]}=B\).

\begin{mainthm}\label{th:hilbert}
Let \(S\to B\) be a surjective holomorphic submersion of connected
compact complex manifolds with connected surface fibres. Write
\(S_B^{[n]}\) for the relative Douady space of length \(n\) zero-dimensional subspaces of the fibres and
\(\cI(S/B)=\sum c(m,\ell)q^my^\ell\). Then
\[
 \sum_{n\ge0}p^n\cI(S_B^{[n]}/B)
    =\prod_{\substack{r\ge1,\,m\ge0\\ \ell\in\Z}}
       \sigma_{p^r q^m y^\ell}\bigl(c(rm,\ell)\bigr)
\]
in \((K^0_{\mathrm{top}}(B)\otimes\Q)[y^{\pm1}][[p,q]]\), with
\(\sigma\) the total symmetric power.
\end{mainthm}

For a single projective surface this is the product formula of
Dijkgraaf, Moore, Verlinde and Verlinde (DMVV) \cite{dmvv} and Borisov and
Libgober \cite[Cor.~6.7]{bl}. For a family, even the coefficient of
\(p^2\) can detect a nonzero class of degree four on the base
(Example~\ref{e:adams}).

\medskip

The paper is organized as follows. In Section~\ref{sec:transfer} we
establish the cancellation formula on intersections of divisors and
apply weak factorization. In Section~\ref{sec:zigzags} we apply this
formula to zigzags and prove Theorem~\ref{th:main} by constructing a
continuous splitting. Section~\ref{sec:ell} contains the proofs of
Theorems~\ref{th:relative} and~\ref{th:top} and the computation at the
cusp. In Section~\ref{sec:fixed} we prove the elliptic McKay formula
by summing over characters and computing the pushforward on a
resolution of the covering. In Section~\ref{sec:quot} we prove the invariance
of orbifold family indices (Theorem~\ref{th:quotient}) and derive
the relative DMVV formula (Theorem~\ref{th:hilbert}). Finally, in
Section~\ref{sec:alg} we prove their algebraic refinements and give
an example in which a determinant of infinite order becomes trivial
in topological \(K\)-theory.

\medskip
\noindent\textbf{Use of artificial intelligence.}
The authors used generative AI tools in developing some of the mathematical
results and proofs and in drafting and revising the manuscript.
The authors assume full responsibility for the mathematics and its presentation.

\section{Discrepancies and change of variables}\label{sec:transfer}
The argument in this section applies to any additive invariant with
the usual projective bundle and blowup formulas. Its application to
double complexes will occupy the next section.

\subsection{Cancellation on closed intersections}

All centres, bundles and maps in the blowup formulas below are
holomorphic. A centre has normal crossings with a divisor if, in
suitable local coordinates, the centre is a coordinate subspace and
the branches of the divisor are coordinate hyperplanes.

Let \(t\) be an indeterminate. Put \(P_0=0\) and
\(P_r=1+t+\cdots+t^{r-1}\) for \(r\ge1\). Let \(J\) be an invariant
of smooth compact complex manifolds with values in a \(\Q(t)\)-vector
space, additive on disjoint unions. Suppose it satisfies
\begin{equation}\label{eq:axioms}
 \begin{aligned}
 J(\PP(V)) &=P_r J(C) &&\text{if \(V\to C\) has rank \(r\)},\\
 J(\Bl_C M)-J(M)&=(P_r-1)J(C)
              &&\text{if \(\operatorname{codim}_M C=r\ge1\)} .
 \end{aligned}
\end{equation}
Here \(C\) is smooth and \(\PP(V)\) parametrizes lines. Let \(D=\sum_{i=1}^s a_iD_i\) have
simple normal crossings on \(M\), with \(a_i\in\Q\), \(a_i>-1\).
Put \(D_I=\bigcap_{i\in I}D_i\), with \(D_\varnothing=M\). Define
\begin{equation}\label{eq:strata}
 w_a=\frac{t-1}{t^{a+1}-1},\qquad
 \widehat J(M,D)=\sum_{I\subseteq\{1,\ldots,s\}} J(D_I)
                             \prod_{i\in I}(w_{a_i}-1).
\end{equation}
Adjoin \(t^{1/N}\) for a common denominator \(N\) when necessary. Since
\(w_0=1\), a component of coefficient zero may be included in the boundary.

\begin{proposition}[Cancellation]\label{p:cancel}
Let \(\sigma:\widetilde M\to M\) blow up a smooth centre of codimension
\(r\ge2\) having normal crossings with \(D\), and let \(E\) be its
exceptional divisor. Then
\[
 \widehat J\bigl(\widetilde M,\sigma^*D+(r-1)E\bigr)=\widehat J(M,D).
\]
\end{proposition}

\begin{proof}
We may blow up the connected components of the centre separately. For a
connected centre \(C\) put
\[
 S=\{i:C\subset D_i\},\quad s_0=|S|,\quad
 b=r-1+\sum_{i\in S}a_i,\quad c_i=w_{a_i}-1,\quad c_I=\prod_{i\in I}c_i .
\]
Here \(b\) is the coefficient of \(E\), and
\(b+1=r-s_0+\sum_{i\in S}(1+a_i)>0\).

Fix \(I_0\) disjoint from \(S\), put \(C_0=C\cap D_{I_0}\), and let
\(I=I_0\cup K\), where \(K\subseteq S\) and \(k=|K|\). Denote by
\(\widetilde D_I\) the intersection of the strict transforms.
In adapted coordinates \(D_K\) sets \(k\) of the \(r\) normal
coordinates of \(C\) equal to zero. Although \(C\cap D_I=C_0\)
is independent of \(K\), its ambient stratum varies. If \(k<r\),
\[
 \widetilde D_I=\Bl_{C_0}D_I,\qquad
 E\cap\widetilde D_I=\PP(N_{C_0/D_I}),\qquad
 \rk N_{C_0/D_I}=r-k.
\]
For \(k=r\), \(C_0\) is a union of components of \(D_I\). These
components disappear from \(\widetilde D_I\), since a point of
\(\PP^{r-1}\) cannot have all \(r\) homogeneous coordinates zero.
Then \(E\cap\widetilde D_I=\varnothing\). In both cases, using
\(P_0=0\), we obtain
\[
 \begin{aligned}
 J(\widetilde D_I)-J(D_I)&=(P_{r-k}-1)J(C_0),\\
 J(E\cap\widetilde D_I)&=P_{r-k}J(C_0).
 \end{aligned}
\]
The change in \eqref{eq:strata} for this \(I_0\) is consequently
\[
        J(C_0)c_{I_0}
          \sum_{K\subseteq S}c_K\bigl(w_bP_{r-|K|}-1\bigr).
\]
To evaluate the sum, use \(t+c_i=t^{1+a_i}(1+c_i)\). Then
\begin{align*}
 (t-1)\sum_{K\subseteq S}c_KP_{r-|K|}
   &=t^{r-s_0}\prod_{i\in S}(t+c_i)-\prod_{i\in S}(1+c_i)\\
   &=(t^{1+b}-1)\prod_{i\in S}(1+c_i).
\end{align*}
Thus \(w_b\sum_K c_KP_{r-|K|}=\prod_{i\in S}(1+c_i)=\sum_K c_K\).
\end{proof}

\begin{remark}\label{r:weight}
For \(a\in\Z_{\ge0}\), \(w_a=P_{a+1}^{-1}\) is the reciprocal of the
Dolbeault polynomial of \(\PP^a\), written in \(t=uv\).
The exceptional fibre has polynomial \(P_r\) even when \(b\ne r-1\).
For instance, let \(D=-\tfrac12(D_1+D_2)\) for two distinct lines in
\(\PP^2\). Blow up their intersection. Here \(b=0\) and
\(w_{-1/2}-1=\sqrt t\). The lines are unchanged as curves, but
their strict transforms are disjoint. The change in \(\widehat J\) is
\[
                   tJ(\mathrm{pt})-(\sqrt t)^2J(\mathrm{pt})=0 .
\]
Give the strict transforms the same boundary coefficients. Then
\eqref{eq:log} holds, although the two surfaces have
\(K^2=9\) and \(8\). In particular the surfaces themselves cannot be
\(K\)-equivalent.
\end{remark}

\begin{example}[Linearly equivalent boundaries]\label{e:line}
Write \(\widehat H\) for \(\widehat J\) of \eqref{eq:strata} with
\(J=H\) and \(t=uv\). On \(\PP^1\) put \(\Delta_1=\tfrac12(p_1+p_2)\) and
\(\Delta_2=\tfrac13(q_1+q_2+q_3)\), with distinct points. The divisors
\(6(K+\Delta_i)\) are linearly equivalent. Yet, for \(u=v=1\), the Dolbeault polynomial in \eqref{eq:strata} gives
\[
 \widehat H(\PP^1,-\Delta_1)=2+2(2-1)=4,\qquad
 \widehat H(\PP^1,-\Delta_2)=2+3(3/2-1)=7/2 .
\]
Indeed \(w_{-\delta}(1)=1/(1-\delta)\) by continuity.
Thus linear equivalence of the log canonical divisors after clearing
denominators cannot replace \eqref{eq:log}.
\end{example}

\subsection{Comparison on a common modification}\label{sec:bir}

For a modification \(f:W\to X\) of smooth manifolds, write \(R_f\) for
the zero divisor of \(\det df\). It is effective and exceptional. For
a further modification \(h\) the determinant identities give
\begin{equation}\label{eq:jac}
 \cO_W(R_f)\simeq K_W\otimes(f^*K_X)^{-1},\qquad
 R_{f\circ h}=R_h+h^*R_f .
\end{equation}

For a blowup \(\sigma\) along a smooth centre of codimension \(r\),
\(R_\sigma=(r-1)E\), as one sees in any blowup chart.

\begin{lemma}[Canonical bundles]\label{l:jac}
On a common modification of connected compact complex manifolds, if
\((f^*K_X)^{\otimes m}\simeq(g^*K_Y)^{\otimes m}\) for some
\(m>0\), then \(R_f=R_g\) and \(f^*K_X\simeq g^*K_Y\).
\end{lemma}
\begin{proof}
A meromorphic function on \(W\) with poles bounded by \(mR_f\)
descends to a holomorphic function off a subset of codimension at
least two on \(X\). Hartogs extension and compactness give
\[
 H^0(W,\cO_W(mR_f))=\C\,s_{mR_f},
\]
where \(s_{mR_f}\) is the canonical section. An isomorphism
\(\cO_W(mR_f)\simeq\cO_W(mR_g)\) carries one canonical section to a
nonzero multiple of the other. Taking zero divisors gives
\(mR_f=mR_g\). Now apply \eqref{eq:jac}.
\end{proof}

We shall use the analytic case of the weak factorization theorem.
In \cite[\S0.3, category~2, Thm.~0.3.1 and the second remark following it]{akmw}
the objects are compact complex manifolds and the maps are
bimeromorphic. Parts (4), (5) and (6) give functoriality, the maps to
the endpoints and compatibility with the boundary, respectively.
Projectivity in part (5) is relative to an endpoint.

\begin{theorem}[Weak factorization {\cite{akmw}}]\label{th:akmw}
A bimeromorphic map between compact complex manifolds which is
an isomorphism over a common dense open set \(U\) with analytic complements factors into blowups and
blowdowns along smooth centres disjoint from \(U\).
Each intermediate model admits a modification to one of the endpoints
extending the given identification over \(U\). For a finite group acting
equivariantly on the initial diagram, the factorization may be chosen
equivariantly by functoriality \cite[Thm.~0.3.1(4)]{akmw}.
If the complements of \(U\) at both ends are simple normal crossings
divisors, the centres can be chosen to meet the induced boundaries
normally.
\end{theorem}

We use this theorem separately over \(X\) and \(Y\). If both
endpoints map to \(X\) and the maps agree on \(U\), composition with
an endpoint projection gives a map to \(X\) on each intermediate
model. These maps commute with each arrow since they agree on \(U\).

\begin{lemma}\label{l:common}
Let \(f,g\) be a common modification of smooth pairs as in
Theorem~\ref{th:relative}, satisfying \eqref{eq:log}.
If \(J\) satisfies \eqref{eq:axioms}, then on a suitable higher model
\(W'\) with common discrepancy divisor \(D\),
\[
   \widehat J(X,-\Delta_X)=\widehat J(W',D)=\widehat J(Y,-\Delta_Y).
\]
In particular, with zero boundaries, \(J(X)=J(Y)\) for
\(K\)-equivalent manifolds.

There is also a homological assertion, independent of the hypotheses
on \(J\). Suppose that \(C(M,D)\in H_*(M;\C)\otimes_\C\cM\) is
assigned to each smooth compact pair with simple normal crossings
discrepancy divisor of coefficients greater than \(-1\). Suppose that
for every admissible blowup of codimension \(r\) one has
\[
 \sigma_* C(\wt M,\sigma^*D+(r-1)E)=C(M,D).
\]
If \(pf=p'g\), then for \(h:W'\to W\) as above,
\begin{equation}\label{eq:classcomparison}
 p_*C(X,-\Delta_X)=(pfh)_*C(W',D)=p'_*C(Y,-\Delta_Y).
\end{equation}
\end{lemma}
\begin{proof}
Choose a dense common open set \(U\) with analytic complement over
which \(f\) and \(g\) are isomorphisms, avoiding both boundaries.
Principalize the complements on \(X\) and \(Y\) by smooth blowups
compatible with the boundaries and all preceding exceptional divisors
\cite{bm}. On the models \(X'\) and \(Y'\)
the complements of \(U\) are simple normal crossings divisors. Resolve the graph to obtain
a smooth \(W'\) dominating \(W,X',Y'\), and principalize its boundary,
throughout keeping \(U\) fixed.

Apply Theorem~\ref{th:akmw} to \(W'\to X'\) relative to \(U\).
On every intermediate model \(v:M\to X\) put
\(D_v=R_v-v^*\Delta_X\). Its support lies in the boundary.
We check that its coefficients exceed \(-1\). On a relatively compact
coordinate polydisc \(V\) write \(\Delta_X=\sum_i\delta_i(x_i=0)\)
and put \(d\mu=\prod_i|x_i|^{-2\delta_i}\,dV_X\), with \(dV_X\)
Euclidean volume. For the isomorphism locus \(V^\circ\subset V\)
away from the boundary,
\[
 \int_{v^{-1}(V^\circ)}v^*d\mu
     =\int_{V^\circ}d\mu\le\int_Vd\mu<\infty .
\]
At a general point of a component \(s=0\) of coefficient \(a\),
\(v^*d\mu=u|s|^{2a}dV_M\) with \(u>0\) smooth. The omitted analytic
set has measure zero. After restricting to a smaller polydisc the smooth factor is bounded below by a positive constant. The displayed bound implies
\(\int_0^\varepsilon r^{2a+1}\,dr<\infty\), hence \(a>-1\).

For a blowup arrow \(\sigma\) of codimension \(r\), \eqref{eq:jac}
gives the transformation law
\[
              D_{v\circ\sigma}=\sigma^*D_v+(r-1)E .
\]
Proposition~\ref{p:cancel} applies in either direction. Including the
initial blowups gives \(\widehat J(X,-\Delta_X)=\widehat J(W',D_{W'/X})\).
The same argument over \(Y\) gives the other equality, since
\eqref{eq:log} and \eqref{eq:jac} identify the divisors on \(W'\).
Indeed, if \(h:W'\to W\), the common divisor is
\(R_h+h^*(R_f-f^*\Delta_X)\). For zero boundaries apply Lemma~\ref{l:jac}.

For the second assertion, consider an arrow \(\sigma:M_1\to M_0\)
on the \(X\)-side, with maps \(v_i:M_i\to X\). Since
\(v_1=v_0\sigma\), functoriality of proper pushforward gives
\[
 (pv_1)_* C(M_1,D_{v_1})
 =(pv_0)_*\sigma_* C(M_1,D_{v_1})
 =(pv_0)_* C(M_0,D_{v_0}).
\]
This compares classes in the same group whichever way the arrow is
traversed. Iterating on the two sides, including the preliminary
blowups, proves \eqref{eq:classcomparison}, since the two maps on
\(W'\) agree.
\end{proof}

\section{The double complex of smooth forms}\label{sec:zigzags}
\subsection{Dolbeault cohomology}\label{sec:hodge}

Recall that
\(H(M)=\sum_{p,q}h_{\db}^{p,q}(M)u^pv^q\).

\begin{theorem}[Dolbeault blowup formula {\cite{meng,ryy,stelbl}}]\label{th:hodge}
For a rank \(r\) bundle \(V\to C\) and a smooth centre
\(C\subset M\) of codimension \(r\), respectively, we have
\[
  H(\PP(V))=P_r(uv)H(C),\qquad
  H(\Bl_C M)-H(M)=(P_r(uv)-1)H(C).
\]
\end{theorem}
\begin{proof}
Take column cohomology in Stelzig's comparisons
\eqref{eq:blowup} below. They give
\[
 \begin{aligned}
 H^{p,q}_{\db}(\PP(V))&\cong
      \bigoplus_{j=0}^{r-1}H^{p-j,q-j}_{\db}(C),\\
 H^{p,q}_{\db}(\Bl_C M)&\cong H^{p,q}_{\db}(M)\oplus
      \bigoplus_{j=1}^{r-1}H^{p-j,q-j}_{\db}(C).
 \end{aligned}
\]
Multiplication by \(u^pv^q\) and summation give the formulas.
\end{proof}

\begin{corollary}\label{c:hodge}
For \(K\)-equivalent compact complex manifolds \(X,Y\),
\(h^{p,q}_{\db}(X)=h^{p,q}_{\db}(Y)\) for all \(p,q\).
\end{corollary}
\begin{proof}
Use \(\Q(t)\hookrightarrow\Q(u,v)\), \(t\mapsto uv\).
Lemma~\ref{l:common} applies to \(H\). Compare the coefficients of
\(u^pv^q\).
\end{proof}

\subsection{Multiplicities of zigzags}

For the moment we regard the spaces of forms as complex vector spaces. A bounded double complex over
a field is a direct sum of squares and zigzags, with unique
multiplicities \cite[Thm.~3]{stel}. A square has four one-dimensional
terms and is exact in both directions. A zigzag has one-dimensional
terms on a path of alternating horizontal and vertical edges, with
arrows alternately pointing in and out. A single vertex is allowed.
The position of the path in the plane of bidegrees is part of its shape.

More precisely, write \(C(Z)\) for the elementary complex of shape
\(Z\). For a bounded double complex \(A\) over \(\C\), define
\(\operatorname{mult}_Z(A)\) to be the cardinality of the set of
copies of \(C(Z)\) in an algebraic direct sum decomposition into
elementary complexes. Stelzig's uniqueness theorem
\cite[Thm.~3]{stel} makes this cardinal independent of the
decomposition. Boundedness here concerns the bidegrees. The individual
spaces need not be finite-dimensional. We use no topological splitting
at this stage.

For a zigzag shape \(Z\), let \(Z[j]\) be its translate by \((j,j)\). Define
\begin{equation}\label{eq:count}
 J_Z(M;t)=\sum_{j\in\Z}
       \operatorname{mult}_{Z[j]}(\cA_M)t^j\in\Z[t,t^{-1}] .
\end{equation}
Only finitely many translations of a given shape fit in the bidegrees
of \(M\). Every zigzag contributes to the cohomology of some row or
column. These groups are finite-dimensional on a compact complex
manifold, so the coefficients in \eqref{eq:count} are finite as well.

\begin{proposition}\label{p:zig}
If \(X,Y\) are \(K\)-equivalent, every zigzag has the same multiplicity
in \(\cA_X\) and \(\cA_Y\). In particular the two double complexes
are \(E_1\)-equivalent.
\end{proposition}
\begin{proof}
Use the shift \(A[j]^{p,q}=A^{p-j,q-j}\). For a bundle of rank \(r\)
and a centre of codimension \(r\), respectively, Stelzig's comparisons
give
\begin{equation}\label{eq:blowup}
 \cA_{\PP(V)}\simeq_1\bigoplus_{j=0}^{r-1}\cA_C[j],\qquad
 \cA_{\Bl_C M}\simeq_1\cA_M\oplus\bigoplus_{j=1}^{r-1}\cA_C[j].
\end{equation}
Here we use \(E_1\)-equivalences inducing isomorphisms on each row and
column cohomology group. The symbol \(\simeq_1\) allows a chain of
such maps \cite[Prop.~5, Thm.~10]{stelbl}, \cite[Thm.~26]{stel}.
By \cite[Prop.~11]{stel}, an \(E_1\)-equivalence preserves every
zigzag multiplicity. A diagonal shift by \(j\) multiplies the
contribution to \eqref{eq:count} by \(t^j\). Thus \(J_Z\) satisfies
\eqref{eq:axioms}. Lemma~\ref{l:common} gives
\[
 J_Z(X;t)=\sum_I J_Z(D_I;t)\prod_{i\in I}(w_{a_i}-1)=J_Z(Y;t).
\]
Compare the coefficients of \(t^j\) in the two Laurent polynomials.
This proves the first assertion. Identify the corresponding zigzag
summands and send all squares to zero. The resulting map is an
\(E_1\)-equivalence, since a square is exact in both directions.
\end{proof}

We now allow singularities. Let
\((Y,\Gamma)\) be a normal compact complex pair with rational boundary.
Assume the pair is Kawamata log terminal. Then \(K_Y+\Gamma\) is
\(\Q\)-Cartier and on a log resolution \(\rho:W\to Y\) we have
\[
 D_\rho=K_W-\rho^*(K_Y+\Gamma)=\sum_i a_iD_i,\qquad a_i>-1 .
\]
The relative divisor is computed locally by pulling back a generator
of a Cartier multiple of \(K_Y+\Gamma\). Its support includes the
strict transforms of boundary components of nonzero coefficient.

\begin{corollary}[Singular pairs]\label{c:sing}
For every zigzag shape \(Z\), the rational function
\(\widehat J_Z(W,D_\rho)\) of \(t^{1/N}\) is independent of the log
resolution, with \(N\) a common denominator of the discrepancies.
\end{corollary}
\begin{proof}
Take a smooth model dominating the two resolutions. Prepare the
boundaries and factor over each resolution as in Lemma~\ref{l:common},
using the open subset of the smooth locus on which both resolutions
are isomorphisms and the boundary is empty. All intermediate models
map to \(Y\). Their discrepancies exceed \(-1\) by log terminality,
and \(D_{v\circ\sigma}=\sigma^*D_v+(r-1)E\). Proposition~\ref{p:cancel}
therefore gives the same value on both sides.
\end{proof}

\begin{proposition}[The projective case]\label{p:bat}
Suppose \((Y,\Gamma)\) is projective and choose a projective
log resolution. Let \(Z_d\) be the single vertex at \((d,0)\).
Then Batyrev's stringy \(E\)-function is
\[
 E_{\st}(Y,\Gamma;u,v)
    =\sum_{d\in\Z}(-u)^d\,
        \widehat J_{Z_d}(W,D_\rho)\big|_{t=uv}.
\]
\end{proposition}
\begin{proof}
Write \(D_I^\circ=D_I\setminus\bigcup_{j\notin I}D_j\) and use
the Hodge--Deligne polynomial with compact supports. The inclusion--exclusion
formula applied to the stringy sum \cite{bat} gives
\[
 \begin{aligned}
 E_{\st}(Y,\Gamma;u,v)
 &=\sum_I E(D_I^\circ;u,v)\prod_{i\in I}w_{a_i}(uv)\\
 &=\sum_I E(D_I;u,v)\prod_{i\in I}(w_{a_i}(uv)-1).
 \end{aligned}
\]
Each \(D_I\) is smooth projective. By the \(\partial\db\)-lemma,
its only zigzags are single vertices \cite{stel}. A vertex at
\((d+j,j)\) contributes
\((-u)^{d+j}(-v)^j=(-u)^d(uv)^j\) to \(E(D_I;u,v)\).
This proves the formula, including \(d<0\), since \(d+j\ge0\).
\end{proof}

\subsection{Continuous splitting and proof of Theorem A}\label{sec:topology}

Write \(\rapid\) for the Fr\'echet space of rapidly decreasing complex
sequences. Its seminorms are \(\|x\|_k=\sup_{j\ge0}(1+j)^k|x_j|\)
for \(k\ge0\).
For a Fr\'echet space \(E\) let \(\square_{p,q}(E)\) be the square on \(E\)
generated in bidegree \((p,q)\). Its other three copies of \(E\)
are labelled by \(\partial,\db,\partial\db\), respectively.

\begin{proposition}[Splitting]\label{p:topology}
For a compact complex manifold \(M\) of dimension \(n\) there is a
topological direct sum of double complexes
\begin{equation}\label{eq:smoothsplit}
     \cA_M\cong F_M\oplus
                  \bigoplus_{0\le p,q<n}\square_{p,q}(\rapid),
\end{equation}
where \(F_M\) is finite-dimensional and \(\partial\db F_M=0\).
\end{proposition}

\begin{proof}
Put \(L=\partial\db\) and, for \(0\le p,q<n\), set
\[
 E_{p,q}=\operatorname{im}\bigl(L:\cA^{p,q}(M)\longrightarrow
                  \cA^{p+1,q+1}(M)\bigr).
\]
The subscripts record the source. We use \(E_{p,q}\) as an ungraded
coefficient space in the abstract square \(\square_{p,q}(E_{p,q})\).
Only its last copy is included in \(\cA_M\) by the identity. The first
copy maps to \(\cA^{p,q}(M)\) by the right inverse of \(L\) below.
Choose a Hermitian metric and set \(T=\db^*\partial\). We use
the fourth-order Bott--Chern Laplacian
\cite[\S2.b, Thm.~2.2]{schw}
\[
 \Box_{BC}=LL^*+L^*L+TT^*+T^*T+\partial^*\partial+\db^*\db .
\]
Its principal symbol at a real covector \(\xi\) is
\(|\xi^{1,0}|^2|\xi^{0,1}|^2\) times the identity. Let \(G\) be its
Green operator. In bidegree \((p+1,q+1)\) put
\[
                  P=LL^*G,\qquad R=L^*G|_{E_{p,q}} .
\]
In the decomposition \(1=H+\Box_{BC}G\), with \(H\) harmonic
projection, every term except \(LL^*G\) has image orthogonal to
\(\operatorname{im}L\). Indeed \(L^*H=0\) and
\(L^2=TL=T^*L=\partial L=\db L=0\).
In particular, for \(\alpha\in E_{p,q}\) the difference
\(\alpha-P\alpha\) belongs both to \(E_{p,q}\) and to its orthogonal
complement, so it is zero. This proves closedness in the smooth
topology without assuming closed range in advance. Thus \(P\)
projects continuously onto \(E_{p,q}\) and \(LR=1\)
there. Continuity in the smooth topology follows from elliptic
regularity.

We next split all squares at once. On the square with
generator \(v\), order the corners by \(v,\partial v,\db v,Lv\).
For each \((p,q)\) define maps
\[
 \square_{p,q}(E_{p,q})\xrightarrow{\ i_{p,q}\ }\cA_M
 \xrightarrow{\ \pi_{p,q}\ }\square_{p,q}(E_{p,q})
\]
by the following table, with zero entries in all other bidegrees.
\[
\begin{array}{c|cccc}
 & (p,q)&(p+1,q)&(p,q+1)&(p+1,q+1)\\ \hline
 i_{p,q}&R&\partial R&\db R&1\\
 \pi_{p,q}&PL&-P\db&P\partial&P
\end{array}
\]
Write \(i_{00},i_{10},i_{01},i_{11}\) for the entries of the first
row and use the same subscripts for the second row. Since
\(\db\partial=-L\), \(\partial\db=L\) and \(LR=1\), the four edges
of the square give
\[
\begin{array}{ll}
 \partial i_{00}=i_{10}, & \db i_{00}=i_{01},\\
 \db i_{10}=-i_{11}, & \partial i_{01}=i_{11},\\[2pt]
 \pi_{10}\partial=\pi_{00}, & \pi_{01}\db=\pi_{00},\\
 \pi_{11}\db=-\pi_{10}, & \pi_{11}\partial=\pi_{01}.
\end{array}
\]
The remaining composites vanish by \(\partial^2=\db^2=0\) and
\(L\partial=L\db=\partial L=\db L=0\), including the arrows
entering from outside the square. Thus both rows define morphisms.
Their composite on the generator is \(PLR=1\), hence is the identity
on the entire square.

Assemble these maps into \(i\) and \(\pi\) for the sum of squares.
The morphism \(\pi_{a,b}i_{p,q}\) is determined by its value at the
generator. If it is nonzero, then \((p,q)\) belongs to the square
based at \((a,b)\). Thus \(a\le p\) and \(b\le q\), with at least one
strict inequality off the diagonal. Consequently
\[
 \pi i=1+N,\qquad N^{2n+1}=0,\qquad
 s=i\sum_{j=0}^{2n}(-N)^j,\qquad \pi s=1,
\]
since \(N\) strictly lowers the sum of the initial indices.
The mutually inverse maps
\[
 \eta\longmapsto(\eta-s\pi\eta,\pi\eta),\qquad
 (\alpha,\beta)\longmapsto\alpha+s\beta
\]
split off the sum of squares continuously.

In each bidegree \((p,q)\) with \(p,q<n\), the first column of the
table shows that \(PL\) vanishes on \(F_M=\ker\pi\). Since \(P\)
is the identity on the image of \(L\), we obtain \(L|_{F_M}=0\).
In the remaining bidegrees \(L\) vanishes for dimension reasons.
Hence its algebraic decomposition contains only zigzags. Their number
is finite, since each contributes to the cohomology of a row or column
of \(\cA_M\). It remains to identify \(E_{p,q}\) for \(0\le p,q<n\).

Each \(E_{p,q}\) is complemented in \(\rapid\). In fact, a finite
partition of unity in coordinate charts exhibits the space of forms
as a complemented subspace of a finite sum of spaces of smooth
functions on tori. Extend the localized coefficients by zero and
recover the form by cutoffs equal to one on their supports. Fourier
series identify this finite sum with \(\rapid\), by ordering the
frequencies by length. Indeed the number of frequencies of length at
most \(R\) grows as a positive constant times \(R^{2n}\), so the
Schwartz seminorms give the same topology in either indexing. Now
use the projection \(P\).

Conversely \(E_{p,q}\) contains a complemented copy of
\(C^\infty(S^1)\cong\rapid\). Choose coordinates about the circle
\(\{|z_1|=1,\ z_2=\cdots=z_n=0\}\) inside a chart. Since \(p,q<n\), there is a constant coordinate monomial
\(\omega\) of type \((p,q)\) omitting \(dz_1,d\bar z_1\). Choose a cutoff \(\chi\) supported where
\(z_1\ne0\) in the chart and equal to one near the circle. Define
\[
 j(f)=L\bigl(2\chi(z)(|z_1|-1)^2f(z_1/|z_1|)\,\omega\bigr).
\]
The function \(h=2(|z_1|-1)^2\) and its first derivatives vanish
on the circle. There
\[
 \frac{\partial^2 h}{\partial z_1\partial\bar z_1}
       =4\left|\frac{\partial |z_1|}{\partial z_1}\right|^2=1 .
\]
Restriction of the \emph{coefficient} of
\(dz_1\wedge d\bar z_1\wedge\omega\) to the circle is therefore a
continuous left inverse of \(j\).

Finally write \(E_{p,q}\cong\rapid\oplus W\). Then \(W\) is
complemented in \(\rapid\), say \(\rapid\cong W\oplus U\). Write
\(\rapid(V)\) for sequences in \(V\) rapidly decreasing in each
continuous seminorm. Enumeration of pairs of integers by diagonals
gives \(\rapid(\rapid)\cong\rapid\). Consequently
\[
 \rapid\oplus W
 \cong\rapid(W)\oplus\rapid(U)\oplus W
 \cong\rapid(W)\oplus\rapid(U)\cong\rapid ,
\]
where the middle map inserts the extra \(W\) at the start of the
\(W\)-sequence.
\end{proof}

\begin{proof}[Proof of Theorem~\ref{th:main}]
Proposition~\ref{p:zig} identifies the zigzags of \(F_X\) and \(F_Y\),
so these finite double complexes are isomorphic. The square summands
in \eqref{eq:smoothsplit} agree since \(\dim X=\dim Y\). Taking the
direct sum gives a continuous isomorphism with continuous inverse.
It preserves the two filtrations of the total complex and induces
\eqref{eq:rank} and the asserted cohomology isomorphisms.
\end{proof}

\subsection{Examples of the effect of a blowup}\label{sec:examples}

In dimension at most three the centres in a weak factorization are
points and curves, up to trivial blowups. Their zigzags are single
vertices by the \(\partial\db\)-lemma \cite{stel}. Thus for
bimeromorphic \(X,Y\) in these dimensions \eqref{eq:blowup} gives
\[
 \operatorname{mult}_Z(\cA_X)=\operatorname{mult}_Z(\cA_Y)
                  \qquad\text{if \(Z\) has more than one vertex}.
\]
In dimension four a blowup can change a longer zigzag.

\begin{example}[A Hopf surface]\label{e:hopf}
We use Stelzig's example \cite[p.~36, after Cor.~28]{stel}
to see the contribution of the discrepancy.
Let \(S=(\C^2\setminus\{0\})/\langle z\mapsto 2z\rangle\) be a Hopf
surface. Blow up \(M=S\times\PP^2\) along \(S\times\{p\}\), and call
the exceptional divisor \(D\). Since \(S\) is diffeomorphic to
\(S^1\times S^3\), its first Betti number is odd. Hence the
\(\partial\db\)-lemma fails and a zigzag \(Z\) of length greater
than one occurs \cite{stel}. Indeed, if all zigzags were single vertices, the two contributions
to \(b_1\) from \((1,0)\) and \((0,1)\) would be equal by conjugation.
See also the explicit decomposition in \cite[p.~36]{stel}.
Choose \(Z\) to be a longer zigzag occurring in \(\cA_S\). The
constant coefficient of \(J_Z(S;t)\) is then at least one. Put
\(J=J_Z\). Then
\[
 \begin{aligned}
 J(\Bl_{S\times\{p\}}M)-J(M)&=t\,J(S)\ne0,\\
 (w_1-1)J(D)&=-\frac{t}{1+t}(1+t)J(S)=-t\,J(S).
 \end{aligned}
\]
The discrepancy term cancels precisely the new copies of \(Z[1]\)
and its translates.
\end{example}

\begin{example}[Two small resolutions]\label{e:flop}
Let \(U,V\) be rank-two bundles on a compact complex manifold \(S\).
In \(\PP_S(\operatorname{Hom}(U,V)\oplus\cO)\) take the fibrewise
quadric cone \(Q=\{[A:w]:\bigwedge^2 A=0\}\). Over \(A\ne0\) there
are two distinguished lines, the image of \(A\) in \(V\) and the image
of \(A^\vee\) in \(U^\vee\). Recording the first or the second gives
resolutions \(X_+\to Q\) and \(X_-\to Q\). For the tautological line
\(\ell\) on \(\pi:\PP_S(V)\to S\),
\[
             X_+=\PP_{\PP_S(V)}\bigl((\ell\otimes\pi^*U^\vee)\oplus\cO\bigr).
\]
For the other resolution interchange \(V\) and \(U^\vee\). The exceptional
loci are \(\PP_S(V)\) and \(\PP_S(U^\vee)\), each of codimension two.
Recording both lines gives maps \(b_\pm:W\to X_\pm\). In the chart
\(w=1\) each map is the blowup of the zero section of a rank-two
bundle. Outside the zero section the other line is already determined.
Consequently
\[
 R_{b_+}=D=R_{b_-},\qquad D=\PP_S(V)\times_S\PP_S(U^\vee).
\]
This proves \(K\)-equivalence. Applying the projective bundle formula
twice yields
\begin{equation}\label{eq:flop}
       J_Z(X_+;t)=J_Z(X_-;t)=(1+t)(1+t+t^2)J_Z(S;t).
\end{equation}

The two resolutions are never isomorphic over \(Q\).
In a single fibre choose \(0\ne v\in V_s\) and independent
\(\lambda_1,\lambda_2\in U_s^\vee\). Consider the two arcs
\[
                    [\,t\,v\otimes\lambda_i:1\,],\qquad i=1,2 .
\]
For \(t\ne0\) each arc has a unique lift to either resolution.
The two lifts have the same limit \([v]\) on \(X_+\) and distinct
limits \([\lambda_1],[\lambda_2]\) on \(X_-\). An isomorphism over
\(Q\) would carry the first pair of lifts to the second, contrary to
continuity.

For a nonzero differential take \(S\) to be the Iwasawa manifold.
Use coordinates \((a,b,c)\) on the complex Heisenberg group with
product \((a+a',b+b',c+c'+ab')\). The left quotient by its
Gaussian-integer subgroup has the holomorphic coframe
\[
 \alpha=da,\quad\beta=db,\quad\gamma=dc-a\,db,\qquad
 d\alpha=d\beta=0,\quad d\gamma=-\alpha\wedge\beta .
\]
Every holomorphic one-form is a constant linear combination of these
three. Thus \(d_1^{1,0}[\gamma]=-[\alpha\wedge\beta]\ne0\).
In bidegrees \((1,0)\) and \((2,0)\) only the unshifted copy of
\(\cA_S\) contributes to \eqref{eq:blowup}. It follows that
\[
                   \rk d_{1,X_+}^{1,0}=\rk d_{1,X_-}^{1,0}=1 .
\]
For the interior differential in the introduction put
\(r^{p,q}(M)=\rk d_{1,M}^{p,q}\). Since the two bundle comparisons
in \eqref{eq:flop} have shift polynomial \(1+2t+2t^2+t^3\),
\[
 r^{2,1}(X_\pm)=r^{2,1}(S)+2r^{1,0}(S)=r^{2,1}(S)+2 .
\]
Indeed the remaining shifts would have negative second index on \(S\).
The two translated copies are visible in the interior.
\end{example}

\section{Elliptic classes and the family index}\label{sec:ell}

\subsection{The characteristic series}

Recall that \(\theta(v)=\theta_1(v,\tau)\) is the odd Jacobi theta function
with simple zeros at \(\Z+\tau\Z\). Coefficients are in the field
\(\cM\) of meromorphic functions of \((z,\tau)\in\C\times\mathbb H\).
Set \(q=e^{2\pi i\tau}\) and \(y=e^{2\pi iz}\). For the residue calculation it will be convenient to write the two series of the introduction in the following form
\begin{equation}\label{eq:theta}
\begin{aligned}
 c_\lambda&=\frac{2\pi i\,\theta(-\lambda)}{\theta'(0)},&
 F_\lambda(x)&=c_\lambda^{-1}
          \frac{\theta(x/(2\pi i)-\lambda)}{\theta(x/(2\pi i))},\\
 P_z(x)&=xF_z(x),&
 Q_z(x)&=c_zP_z(x),\qquad
 B_a(x)=\frac{F_{(1+a)z}(x)}{F_z(x)} .
\end{aligned}
\end{equation}
Thus \(F_\lambda(x)=x^{-1}+O(1)\) and \(P_z(0)=B_a(0)=1\).
We evaluate a series on a bundle by taking the product
over its Chern roots. For \(D=\sum_i a_iD_i\) as in \eqref{eq:strata}
write \(d_i=c_1(\cO_M(D_i))\). Define the class and its degree by
\begin{equation}\label{eq:class}
 \begin{aligned}
  \EL(M,D)&=Q_z(TM)\prod_i B_{a_i}(d_i)\cap[M]
                \in H_*(M;\C)\otimes_{\C}\cM,\\
  \Ell(M,D)&=(M\to\mathrm{pt})_*\EL(M,D)\in\cM .
 \end{aligned}
\end{equation}
The coefficients \(a_i\) are discrepancies. Thus the class of a smooth
pair with boundary \(\Delta\) is \(\EL(M,-\Delta)\).
We omit \(D\) in both symbols when \(D=0\).

\subsection{Change of variables}

\begin{proof}[Proof of Theorem~\ref{th:relative}]
Use the factorization in Lemma~\ref{l:common}. Each arrow
on the \(X\) side is over \(X\), hence over \(B\), and likewise
on the \(Y\) side. We need the identity for a single blowup
\(\sigma:\wt M\to M\) in Proposition~\ref{p:cancel}. We will prove,
for every \(\xi\in H^*(M;\C)\),
\begin{equation}\label{eq:pairing}
 \langle\sigma^*\xi,\EL(\wt M,\sigma^*D+(r-1)E)\rangle
                    =\langle\xi,\EL(M,D)\rangle .
\end{equation}
Cancel the common factor \(c_z^{\dim M}\). Write \(e=c_1(\cO(E))\),
use \(S,b\) as in Proposition~\ref{p:cancel}, and put
\[
 A(x)=B_b(x)\prod_{i\in S}B_{a_i}(d_i-x)
                   \prod_{i\notin S}B_{a_i}(d_i).
\]
We take the centre connected, treating disjoint components successively. Since \([\wt D_i]=\sigma^*d_i-\mathbf{1}_{i\in S}\,e\) in cohomology,
the two boundary products are \(A(e)\) and \(A(0)\), with the
coefficients of \(A\) pulled back where appropriate.

Let the circle act on the second factor of \(M\times\PP^1\) with
tangent weight \(1\) at zero. On
\(V=\Bl_{C\times\{0\}}(M\times\PP^1)\) let \(\epsilon\) be the
equivariant first Chern class of the exceptional line bundle, with its
canonical section invariant. Write \(u\) for the circle parameter and
\(n_1,\ldots,n_r\) for the roots of \(N_{C/M}\). The fixed components
have the following normal roots.
\[
 \begin{array}{c|c|l}
 \text{component}& \epsilon &\text{normal roots}\\ \hline
 M\times\{\infty\}&0&-u\\
 \wt M&e&u-e\\
 C&u&u,\ n_1-u,\ldots,n_r-u
 \end{array}
\]
Indeed, the total fibre at zero is the sum of \(\wt M\) and the
exceptional divisor. The last fixed component is the section of
\(\PP(N_{C/M}\oplus\C_1)\) given by the weight-one line. Its normal
bundle there is \(\operatorname{Hom}(\C_1,N_{C/M})\), and the normal
of the exceptional divisor restricts to \(\C_1\).

Pull \(\xi\) and all \(d_i\) back along \(V\to M\). By circle localization \cite{ab}, the
equivariant integral of \(\xi P_z(TV)A(\epsilon)\) is
\begin{align*}
 &\int_M \xi P_z(TM) A(0) F_z(-u)\\
 &\quad+\int_{\wt M}\sigma^*\xi\,P_z(T\wt M) A(e) F_z(u-e)\\
 &\quad+\int_C \xi|_C\,P_z(TC) A(u) F_z(u)
                              \prod_{j=1}^r F_z(n_j-u).
\end{align*}
The integral before localization has no negative powers of \(u\),
degree by degree. In the first two terms
\[
 [u^{-1}]F_z(-u)=-1,\qquad [u^{-1}]F_z(u-e)=1,
 \qquad (u-e)^{-1}=\sum_{k\ge0}e^ku^{-k-1}.
\]
We claim that the third term has zero coefficient of \(u^{-1}\).

After renumbering, \(S=\{1,\ldots,s_0\}\). The epimorphism
\(N_{C/M}\to\bigoplus_{j\le s_0}\cO(D_j)|_C\) allows us to take
\(n_j=d_j|_C\) for these \(j\). Put
\[
 \lambda_j=\begin{cases}
             (1+a_j)z&j\le s_0,\\
             z&j>s_0,
           \end{cases}
 \qquad \Lambda=\sum_{j=1}^r\lambda_j=(b+1)z .
\]
Thus the entire \(u\)-dependence of the last term is given by the
differential
\[
           F_\Lambda(u)\prod_{j=1}^r F_{\lambda_j}(n_j-u)\,du .
\]
Translation by \(2\pi i\) fixes \(F_\lambda\), while translation by
\(2\pi i\tau\) multiplies it by \(e^{2\pi i\lambda}\).
The multiplier of the displayed differential is
\(\exp(2\pi i(\Lambda-\sum_j\lambda_j))=1\). It therefore descends
to \(\C/(2\pi i\Z+2\pi i\tau\Z)\).

Regard the \(n_j\) first as small distinct nonzero complex numbers.
The only possible poles on the elliptic curve are \(0,n_1,\ldots,n_r\).
Choose \(\varepsilon\) with \(\max_j|n_j|<\varepsilon\) so that
the disc contains no translate of any of these points by a nonzero
period. By the residue theorem,
\[
 \frac{1}{2\pi i}\int_{|u|=\varepsilon}
      F_\Lambda(u)\prod_j F_{\lambda_j}(n_j-u)\,du=0.
\]
The integral is holomorphic in all the \(n_j\) near zero. Expanding
on the circle in powers of the \(n_j\) computes the coefficient of
\(u^{-1}\) in the localization expansion, including when roots
coalesce. This proves the claimed vanishing after substitution of the
Chern roots.

The other two coefficients give \eqref{eq:pairing}. Pairing with
all \(\xi\) yields
\[
    \sigma_*\EL(\wt M,\sigma^*D+(r-1)E)=\EL(M,D).
\]
Apply \eqref{eq:classcomparison} with \(C(M,D)=\EL(M,D)\). This proves the assertion without any smoothness
assumption on \(B\). The computation for generic parameters extends
meromorphically.
\end{proof}

\begin{remark}[Log terminal pairs]\label{r:singell}
For a compact complex log terminal pair as in Corollary~\ref{c:sing},
the class
\[
       \EL_{\st}(Y,\Gamma)=\rho_*\EL(W,D_\rho)
\]
is independent of the log resolution. Indeed the same factorization
as in Corollary~\ref{c:sing} reduces the assertion to the last
pushforward identity. Put
\(\Ell_{\st}(Y,\Gamma)=(Y\to\mathrm{pt})_*\EL_{\st}(Y,\Gamma)\).
If two such pairs have equal discrepancy divisors and equal maps to
\(B\) on a common log resolution, their classes have equal images on
\(B\).
\end{remark}

\subsection{The constant Fourier coefficient}

\begin{proposition}[Cusp formula]\label{p:cusp}
Let \(n=\dim Y\) and
\(H_y(x)=x(1-ye^{-x})/(1-e^{-x})\). For the inclusions
\(\iota_I:D_I\hookrightarrow W\),
\begin{equation}\label{eq:cusp}
 y^{n/2}[q^0]\EL_{\st}(Y,\Gamma)=
 \sum_I(\rho\iota_I)_*\bigl(H_y(TD_I)\cap[D_I]\bigr)
                    \prod_{i\in I}\bigl(w_{a_i}(y)-1\bigr).
\end{equation}
\end{proposition}
\begin{proof}
The sine limit of the theta quotients gives
\[
 \begin{aligned}
 [q^0]Q_z(x)&=y^{-1/2}H_y(x),\\
 [q^0]B_a(x)&=w_a(y)\frac{1-y^{a+1}e^{-x}}{1-ye^{-x}}
              =1+(w_a(y)-1)\frac{x}{H_y(x)} .
 \end{aligned}
\]
In the term indexed by \(I\), the product \(\prod_{i\in I}d_i\)
cuts out \(D_I\). Its normal bundle is
\(\bigoplus_{i\in I}\cO(D_i)|_{D_I}\). Adjunction cancels the
corresponding factors \(H_y(d_i)\), giving \eqref{eq:cusp}.
\end{proof}

By Hirzebruch--Riemann--Roch, taking degrees in \eqref{eq:cusp} replaces each Hirzebruch class by
\[
 \chi_{-y}(D_I)=\sum_{p,q}(-1)^{p+q}y^p h^{p,q}_{\db}(D_I).
\]
Take one representative \(Z\) of each orbit of zigzags under diagonal
translation. Write \(\chi_{-y}(Z)\) for the same alternating sum on its column
cohomology. Since \(\chi_{-y}(Z[j])=y^j\chi_{-y}(Z)\) and a square
contributes zero, we have
\begin{equation}\label{eq:zigcusp}
 y^{n/2}[q^0]\Ell_{\st}(Y,\Gamma)
       =\sum_Z\chi_{-y}(Z)\,\widehat J_Z(W,D_\rho)\big|_{t=y}.
\end{equation}
Only finitely many orbits occur on the compact intersections \(D_I\).
Equation \eqref{eq:cusp} retains their maps to \(Y\). The numbers in
\eqref{eq:zigcusp} determine the degree. For a smooth \(M\) this gives
\[
              [q^0]\Ell(M)=y^{-\dim M/2}\chi_{-y}(M).
\]

\subsection{The family index}\label{sec:family}
For a proper holomorphic submersion \(p:X\to B\) use the notation
of \eqref{eq:familyK}. Each coefficient is a finite virtual bundle
before we apply \(p_!\), since \(A_s(V;q^k)=1+O(q^k)\).
At \(q=0\) the coefficient of \(y^{j-d/2}\) is
\((-1)^j p_!\Omega^j_{X/B}\). These indices are defined even when
the dimensions of the individual cohomology groups jump.

\begin{proof}[Proof of Theorem~\ref{th:top}]
For a Chern root \(x\) the theta product gives
\[
 Q_z(x)=y^{-1/2}\frac{x(1-ye^{-x})}{1-e^{-x}}
      \prod_{k\ge1}
      \frac{(1-ye^{-x}q^k)(1-y^{-1}e^x q^k)}
           {(1-e^{-x}q^k)(1-e^x q^k)} .
\]
Thus \(\Td(T)\ch(\cV(T))=Q_z(T)\). The families index theorem
\cite{as} and the tangent sequence of \(p\) give
\begin{equation}\label{eq:top}
  \bigl(Q_z(TB)\ch\cI(X/B)\bigr)\cap[B]
       =p_*\bigl(Q_z(T)\,p^*Q_z(TB)\cap[X]\bigr)=p_*\EL(X).
\end{equation}
Apply Theorem~\ref{th:relative}. The degree-zero term of \(Q_z(TB)\)
is \(c_z^{\dim B}\), invertible in \(\cM\). Compare coefficients and
use the injectivity of the rational Chern character.
\end{proof}

\begin{example}[The first Fourier coefficient]\label{e:obstruction}
Put \(J_q(M)=y^{\dim M/2}\Ell(M)\).
Could the projective bundle formula in \eqref{eq:axioms} hold for
\(J_q\) after allowing a universal parameter \(t=t(q,y)\in\Q(y)[[q]]\)?
Already for projective spaces of dimensions one and two it would give
\(J_q(\PP^1)=1+t\) and \(J_q(\PP^2)=1+t+t^2\), since
\(J_q(\mathrm{pt})=1\). In fact
\[
 J_q(\PP^1)=1+y+3(1+y)(2-y-y^{-1})q+O(q^2).
\]
Indeed the coefficient of \(q\) is the Euler characteristic of
\[
  (1-y\cO(-2))\bigl((1-y)\cO(-2)+(1-y^{-1})\cO(2)\bigr)
\]
by \eqref{eq:familyK}. The first identity determines \(t\) uniquely.
Writing \(a(y)=3(1+y)(2-y-y^{-1})\), we get
\(t=y+a(y)q+O(q^2)\). Thus the coefficient of \(q\) predicted by
the second identity is \((1+2y)a(y)\). In particular,
\[
 [qy^{-1}](1+t+t^2)=-3,\qquad
 [qy^{-1}]J_q(\PP^2)=-\chi(\PP^2,T\PP^2)=-8,
\]
where the last equality follows from the Euler sequence.
\end{example}

\section{The elliptic McKay correspondence}\label{sec:fixed}
Let \(X\) be a connected compact complex manifold with an effective
action of a finite group \(G\). Our aim is to compare the sum of the
fixed point contributions on \(X\) with a single class on a resolution
of \(X/G\). We first study how each term of this sum behaves under an
equivariant blowup.

\subsection{Fixed manifolds and a sum of residues}

The computation in \S\ref{sec:ell} has an equivariant counterpart.
The poles formerly near the origin now lie near several torsion points
of the elliptic curve. A different action on the auxiliary projective
line picks out each of these points.

Fix a commuting pair \(g,h\) in a finite group \(G\) acting
holomorphically on \(M\), and put \(A=\langle g,h\rangle\). For
\(\chi\in A^\vee\) write \(\chi(g)=e^{2\pi i\alpha}\),
\(\chi(h)=e^{2\pi i\beta}\) and put
\[
 t_\chi=2\pi i(\alpha-\tau\beta),\qquad
 F_\lambda^\chi(x)=e^{2\pi i\lambda\beta}F_\lambda(x+t_\chi).
\]
Here \(t_\chi\) is understood modulo the lattice \(2\pi i(\Z+\tau\Z)\). Replacing \(\beta\)
by \(\beta+1\) subtracts \(2\pi i\tau\) from its representative and
multiplies the translated \(F_\lambda\) by \(e^{-2\pi i\lambda}\).
This cancels the change of the exponential. Translation by \(2\pi i\)
has no effect. Thus \(F_\lambda^\chi\) is independent of both lifts.
In additive character notation put
\[
 P_\lambda^\chi(x)=
 \begin{cases}
   xF_\lambda(x)&\chi=0,\\
   F_\lambda^\chi(x)&\chi\ne0,
 \end{cases}
 \qquad B_a^\chi(x)=F_{(1+a)z}^\chi(x)/F_z^\chi(x).
\]
These are regular at the origin over \(\cM\). A superscript \(A\)
on \(P\) or \(B\) means the product on the character roots over a
fixed manifold.

Let \(M\) be compact complex of dimension \(d\), and let
\(D=\sum a_iD_i\) be an invariant simple normal crossings divisor with
\(a_i>-1\). For each orbit \(J\) of \(A\) on its branches put
\[
 L_J=\bigoplus_{i\in J}\cO(D_i),\qquad U_J=\C[J].
\]
The canonical sections specify the permutation linearization on the
sum. On each component \(F\) of \(M^A\) use the class
\[
 \Phi_F(M,D)=P_z^A(TM|_F)\prod_J
       \frac{B_{a_J}^A(L_J|_F)}{B_{a_J}^A(U_J)} .
\]
Here \(a_J\) is the common coefficient. The denominator is a nonzero
meromorphic scalar. If \(F\) misses all the branches of an orbit, the
sections identify the two bundles. If every point stabilizer preserves
the branches through that point, only singleton orbits can meet \(F\).

For such boundaries this is the normalization of Borisov and
Libgober \cite[Def.~3.2]{bl} with boundary \(-D\), after restoring the factor \(c_z^d\) below.
Their change of variables treats each commuting pair separately
\cite[Thms.~3.5, 3.7 and Remarks~3.8, 3.10]{bl}. The permutation
denominator above allows us to work directly on a model where
intersecting branches are exchanged.

Write \(\Phi_{g,h}\) for the sum of \(\Phi_F\cap[F]\) pushed to \(M\).
Our normalization is
\[
 \EL_{\mathrm{orb}}(M,D,G)=\frac{c_z^d}{|G|}
              \sum_{gh=hg}\Phi_{g,h}(M,D).
\]
For \(D=0\) we omit it from the notation.

\begin{lemma}[Equivariant change of variables]\label{l:eqchange}
For an equivariant blowup \(\sigma:\wt M\to M\) in a smooth invariant
centre \(C\) meeting the boundary normally, with
\(\wt D=\sigma^*D+K_{\wt M/M}\), one has
\[
               \sigma_*\Phi_{g,h}(\wt M,\wt D)=\Phi_{g,h}(M,D).
\]
\end{lemma}
\begin{proof}
Work one \(A\)-orbit of connected centres at a time. A nonsingleton
orbit misses \(M^A\), and its exceptional correction is one there. We
may assume \(C\) connected and \(A\)-stable of codimension \(r\ge2\).
The codimension one map is the identity. Set \(S=\{i:C\subset D_i\}\),
a union of orbits, and \(b=r-1+\sum_{i\in S}a_i\).

Put \(\delta_J=\mathbf1_{J\subseteq S}\). The sum of the
strict-transform lines is canonically linearized and satisfies
\[
  \wt L_J\simeq\sigma^*L_J\otimes\cO(-\delta_J E),\qquad
  N_{C/M}\twoheadrightarrow\bigoplus_{J\subseteq S}L_J|_C .
\]
The first identification divides the pulled-back sections by the
exceptional section when \(\delta_J=1\). The second map differentiates
the incident sections. In adapted coordinates it projects onto
\(|S|\) of the normal coordinates. Both constructions commute with
the action of \(A\).

For each \(\kappa\in A^\vee\) use the space
\(V=\Bl_{C\times\{0\}}(M\times\PP^1)\) of \S\ref{sec:ell}.
Let \(A\) act on the affine coordinate at zero by \(\kappa\) and the
circle by weight one. Denote the exceptional line with invariant
section by \(L\). On \(V^A\) integrate the pullback of an arbitrary
\(\xi\in H^*(M;\C)\) times
\[
 P_z^A(TV) B_b^A(L)\prod_J
       \frac{B_{a_J}^A(L_J\otimes L^{-\delta_J})}{B_{a_J}^A(U_J)}
\]
using circle equivariant roots. This integral is a regular power
series in the circle variable \(u\). Localize on \(V^A\) by \cite{ab}.
The simultaneous fixed sets are the \(A\)-fixed parts of the three
rows in \S\ref{sec:ell}. A moving circle line of root \(x+ku\) and
character \(\chi\) contributes \(F_z^\chi(x+ku)\), since exactly the
trivial \(A\)-characters enter the circle Euler denominator.

At infinity the extra factor is \(F_z^{-\kappa}(-u)\).
On a component of \(\wt M^A\) write \((e,\eta)\) for the root and
character of \(L\). The normal factor is \(F_z^{\kappa-\eta}(u-e)\),
since the whole zero fibre is the sum of the two divisors.

Expanding first in the nilpotent class \(e\) gives
\[
 [u^{-1}]F_z^{-\kappa}(-u)=-\mathbf1_{\kappa=0},\qquad
 [u^{-1}]F_z^{\kappa-\eta}(u-e)=\mathbf1_{\kappa=\eta}.
\]
For a nonzero character the translated theta denominator is
nonzero at the origin. In the zero character case the only polar
term is \((u-e)^{-1}\), whose expansion in \(e\) has coefficient
one at \(u^{-1}\). Thus, for a fixed component \(F\subset\wt M^A\),
the sum of its multiplicities is
\(\sum_{\kappa\in A^\vee}\mathbf1_{\kappa=\eta_F}=1\).
Indeed \(A\) acts on the strict transform of \(M\times\{0\}\)
through its action on \(M\), independently of \(\kappa\). The
restriction of \(L\) there is \(\cO(E)\) with its canonical
linearization, since the restricted section cuts out \(E\). Thus
\(\eta\) is independent of \(\kappa\), and the remaining factors
restrict to the prescribed boundary classes.

On \(C^A\) let \((n_j,\chi_j)\) be the normal roots. For a root in
the \(J\)-summand of the quotient above take
\(\lambda_j=(1+a_J)z\), and take \(\lambda_j=z\) on the kernel.
Then \(\Lambda=\sum_j\lambda_j=(1+b)z\). The line \(L\) has root
and character \((u,\kappa)\) here. Combining the boundary and tangent
factors leaves, up to a factor independent of \(u\) and \(\kappa\),
\[
 F_\Lambda^\kappa(u)\prod_j F_{\lambda_j}^{\chi_j-\kappa}(n_j-u)\,du .
\]
The permutation denominators are among the constant factors.
Choose real lifts of both angles of each character and use their
differences as lifts for \(\chi_j-\kappa\). This is legitimate by
the lift independence proved above. With \(v=u+t_\kappa\) one has
\[
 n_j-u+t_{\chi_j-\kappa}=n_j+t_{\chi_j}-v .
\]
Consequently the differential becomes
\[
 e^{2\pi i\sum_j\lambda_j\beta_j}F_\Lambda(v)
              \prod_jF_{\lambda_j}(n_j+t_{\chi_j}-v)\,dv ,
\]
where \(\beta_j\) is the \(h\)-angle of \(\chi_j\).
The \(\kappa\)-phase cancels since
\(\Lambda\beta_\kappa+\sum_j\lambda_j(\beta_j-\beta_\kappa)
=\sum_j\lambda_j\beta_j\).
The same sum relation makes the differential elliptic. The points
\(t_\kappa\) are distinct modulo periods since \(g,h\) generate \(A\).
For small numerical roots choose disjoint discs about these points.
They contain all the poles. Expansion on their boundaries as in
\S\ref{sec:ell} identifies the sum of the \(u^{-1}\) coefficients
with the total residue, hence with zero. The identity of Taylor
coefficients permits coincident and nilpotent roots. The first two
rows now give the assertion after pairing with \(\xi\).
\end{proof}

\begin{corollary}\label{c:eqmod}
If \(f:M\to X\) is a proper equivariant modification of smooth compact
complex manifolds and \(R_f\) has simple normal crossings support, then
\[
                f_*\EL_{\mathrm{orb}}(M,R_f,G)=\EL_{\mathrm{orb}}(X,G).
\]
\end{corollary}
\begin{proof}
Choose an invariant dense open set over which \(f\) is an isomorphism.
Prepare its complements as in Lemma~\ref{l:common}.

To keep track of old components in equivariant principalization,
first blow up the deepest intersections of the old boundary on \(M\).
Continue with strict transforms in descending order of codimension,
stopping before codimension one. At a given depth the centres are disjoint
since their common deeper intersections have already been blown up.
In a boundary chart the new labels form a chain of faces of the original
orthant. Thus distinct components of the same depth are disjoint, and
one can order the invariant blocks by depth. Apply canonical
principalization \cite{bm} with this boundary and the new exceptional
blocks in their order of creation. Lemma~\ref{l:eqchange} applies also
to the preparatory blowups.

Use functorial weak factorization
\cite[Thm.~0.3.1(4)--(6), Remark~2 and \S\S5.4--5.5]{akmw}.
Each intermediate model \(V\) maps equivariantly to \(X\) by composition
with an endpoint projection. The maps commute with the arrows by equality
on the dense open set. For \(v:V\to X\) the divisor \(R_v\) is effective
and supported on the simple normal crossings boundary. Its change under
each arrow is given by \eqref{eq:jac}. Now apply Lemma~\ref{l:eqchange}
before averaging.
\end{proof}

\begin{orbitnote}
The denominator for an orbit can already be seen at the cusp.
Let \(h=1\), and let \(g\) permute a cycle of \(\ell\) branches of
coefficient \(a\). On a connected fixed component, the inverse
equivariant roots \(u_j=e^{-x_j}\chi_j(g)^{-1}\) of \(L_J\), with \(x_j\) the Chern roots of its eigenlines, satisfy
\(\prod_j(1-su_j)=1-s^\ell U\). In fact the summands are cyclically
identified lines there, and \(g^\ell\) on one of them is a scalar.
Thus \(U\) includes the inverse return scalar and the exponential of
minus the sum of the first Chern classes. For \(\C[J]\) one has \(U=1\).
By the sine limit in \S\ref{sec:ell}, the orbit factor at \(q=0\) is
\[
 w_a(y^\ell)\frac{1-y^{\ell(1+a)}U}{1-y^\ell U}
   =1+\bigl(w_a(y^\ell)-1\bigr)\frac{1-U}{1-y^\ell U}.
\]
There is one weight for the whole cycle. For example, interchange two
lines of coefficient one in \(\PP^2\) and blow up their intersection.
The exceptional coefficient is three and
\((1+y)w_3(y)=w_1(y^2)\), precisely the cancellation for the two
interchanged branches.
\end{orbitnote}

\subsection{The quotient formula}\label{sec:mckay}

We give the details of the passage from a covering to a resolution.
We use the theta identity of Borisov and Libgober \cite[Lemma~8.1]{bl}.
The geometry needed to apply it can be described in terms of meridians
of a normal crossings divisor.

\begin{theorem}[Elliptic McKay formula]\label{t:mckay}
Let \(G\) act effectively and holomorphically on the connected compact
complex manifold \(X\), and let \(\pi:X\to Y\) and \(\Gamma\) be as in
the introduction. The quotient pair \((Y,\Gamma)\) is Kawamata log
terminal. For a log resolution \(\rho:W\to Y\) write
\(D_\rho=K_W-\rho^*(K_Y+\Gamma)\). Then
\[
  \pi_*\EL_{\mathrm{orb}}(X,G)=\rho_*\EL(W,D_\rho)
                \quad\text{in }H_*(Y;\C)\otimes_\C\cM.
\]
\end{theorem}

Canonical differences here are relative divisors. Locally take a
multiple making the log canonical sheaf invertible and compare its
pulled back frame with a pluricanonical frame upstairs. This convention
needs no global meromorphic volume form. Indeed on a small linear
quotient the tensor product of the translates of a volume form is
invariant and nowhere zero. The codimension one ramification formula
and normality give the log canonical trivialization after taking a
sufficiently divisible power. In particular
\(\pi^*(K_Y+\Gamma)=K_X\) in this convention.

\subsubsection*{The covering of a resolution}\label{sec:cover}

First arrange that the complement of an open set on which \(\rho\)
is an isomorphism and the covering is free pulls back to a reduced
simple normal crossings boundary \(D=\bigcup_i D_i\) on \(W\).
Extra principalizations on \(W\) are allowed. Write \(D_\rho=\sum_i
a_iD_i\), including zero coefficients.

Let \(U\subset Y\) be the chosen open set. Denote by \(\bar M\)
the normalization of the reduced closure of the copy of
\(\pi^{-1}(U)\) in \(W\times_Y X\). This is the unique component
dominating \(W\), since the complement of a proper analytic set in
the connected manifold \(X\) is connected. Write \(\bar t:\bar M\to W\)
and \(\bar f:\bar M\to X\) for the projections. The former is finite
by base change and finiteness of analytic normalization, and the
latter is a proper modification. The action
\((w,x)\mapsto(w,gx)\) preserves the closure and lifts uniquely to
its normalization. In particular \(\bar t\) is invariant and
\(\bar f\) is equivariant.

We can already check log terminality on this finite model. At the
generic point of a prime \(D_i\) take a prime \(P\) above it with
ramification index \(e\). Normality gives smoothness at a general
point of \(P\). In a normal coordinate the map is \(s\mapsto s^e\)
up to a unit. Comparing Jacobians in
\(\pi\bar f=\rho\bar t\), with the log canonical frames just described,
gives
\begin{equation}\label{eq:ramification-test}
 \operatorname{ord}_{P}(\operatorname{Jac}\bar f)
       =(e-1)+e a_i,\qquad
 1+a_i=\frac{1+\operatorname{ord}_{P}(\operatorname{Jac}\bar f)}{e}>0 .
\end{equation}
The nonnegativity in this calculation uses only the holomorphic map
to the smooth space \(X\) near that general point. The argument works
on any log resolution, before any extra principalization. This proves
the first assertion of Theorem~\ref{t:mckay} and is the local
analytic analogue of \cite[Prop.~2.6]{bl}.

We choose a modification of \(\bar M\) for which the map to \(W\)
is monomial in boundary coordinates. This property will be used both
for the logarithmic differential and for pushforward.
Over a polydisc
meeting precisely \(k\) branches the open covering is a disjoint union
of connected coverings of \((\Delta^*)^k\times\Delta^{d-k}\), where
\(d=\dim X\).
Choose a lift of a base point. Lifting positive meridians defines
a homomorphism with kernel \(N'\) and image \(H\),
\[
 N'\subset N=\Z^k,\qquad H=N/N'\subset G .
\]
Changing the lift conjugates the homomorphism. The regular \(G\)-fibre
breaks up into \(|G|/|H|\) orbits of this monodromy group. There are
therefore \(|G|/|H|\) connected local covers, each of degree \(|H|\).
Continuation along a stratum may permute the covers.
On each of them the normalization is the toric chart for the positive
orthant in \(N'\) times the transverse disc, restricted over the polydisc.
Indeed the inclusion of dual semigroup rings is integral and finite, the
larger ring is normal, and the resulting finite map agrees with the
covering off the axes. Equivalently one can take a common root of all
coordinates and divide by the subgroup corresponding to \(N'\).

Subdivide the orthants regularly in their covering lattices, compatibly
on faces. On a coordinate face the covering lattice is its intersection
with \(N'\), by restriction of monodromy. Label axes by the global
\(D_i\). The lattice is constant along a connected open stratum since
conjugation does not change the kernel. Lifts of a given chart use the
same fan. There are finitely many cones with these face identifications.

We choose subdivisions on the labelled base cones equipped with
their covering lattices and use the same choice on every lift. Thus
the choices are unchanged by deck transformations, including those
permuting the connected local covers. We explain why the choices
can be made simultaneously on all faces.

Start with the simplicial orthants. The multiplicity of a simplicial
cone is the index of the span over \(\Z\) of its primitive generators
in the lattice of its real span. In a cone of maximal multiplicity greater than one choose
a nonzero lattice point of its half-open fundamental parallelepiped.
Subdivide at the primitive ray on it in its minimal face, throughout
the star of that face. In each affected cone the new determinants are
the old determinant multiplied by one of the positive coordinates of
the primitive vector, all strictly less than one. Multiplicities of
faces divide those of containing cones. In particular the ordered pair consisting of the maximum multiplicity
and the number of cones attaining it decreases lexicographically.
The construction terminates in a regular subdivision. Here, if the
chosen point lies on a proper face, one performs the subdivision
on every cone containing that face, including cones belonging to
other coordinate charts. Face labels preclude self-identifications
inside a cone.

We describe the transition maps of the modification. Shrink an
overlap about a point and order the branches through it by their
global labels. In either chart the coordinates belonging to extra
branches are units. Inverting these coordinates restricts the fan to
the corresponding face: on a toric chart the pullback of each such
coordinate is a monomial, so it is invertible precisely off the
divisors on which its order is positive. After splitting the covering
into its local connected components, the lattice on this face is
\(N'\) intersected with its span. The other coordinates give smooth
parameters. Indeed this intersection is saturated in \(N'\), hence
admits a lattice complement, and roots of the invertible coordinates
can be chosen on the smaller polydisc. The two induced subdivisions
are therefore the same in the remaining normal coordinates.

Let \(x'_i=b_ix_i\) be the change of these defining coordinates.
For \(m\in (N')^\vee\), write \(z^m\) for the corresponding character
on the open part of a chosen connected covering. If \(am\in N^\vee\),
then the transition on that open part satisfies
\[
           \left((z')^m/z^m\right)^a=\prod_i b_i^{(am)_i}.
\]
Choose roots of the units on the polydisc. The ratio of the prescribed
transition to the chosen root is constant on the connected open
covering, with values in the \(a\)-th roots of unity. Hence the
transition factor extends as a holomorphic unit. On the chart for a
cone \(\sigma\) apply this argument to generators of
\(\sigma^\vee\cap(N')^\vee\). Their images are regular monomials
times units. They satisfy the semigroup relations by density, and
the smooth parameter functions pull back from the base. This gives
a holomorphic map into the corresponding chart. The inverse
transition extends in the same way. On overlaps and triple overlaps
uniqueness on the dense open covering proves compatibility and the
cocycle identity.

Thus we obtain a proper modification \(r:M\to\bar M\), properness
being local on the target and each local subdivision proper.
The same extension applies to every action map of \(G\): between
the two sheets it covers the identity of the base, with the character
factors given by a torus translation. Since the subdivisions on these
sheets coincide, the extensions are automorphisms. Uniqueness gives
the group law and equivariance of \(r\). The manifold \(M\) is smooth
by regularity of the fans and compact by properness. We have
\[
 f=\bar f r:M\longrightarrow X,\qquad t=\bar t r:M\longrightarrow W,
 \qquad\pi f=\rho t .
\]
The first is an equivariant modification. The boundary \(E\) upstairs
has simple normal crossings. The vector of orders of the \(D_i\)
along a branch distinguishes all rays in a single cone, so two local
branches of one global component cannot meet. Stabilizers act by torus
translations and preserve each incident branch.

Logarithmic differentiation and the ramification formula give
\[
 TM(-\log E)\simeq t^*TW(-\log D),\qquad R_f+E=t^*(D_\rho+D).
\]
For the first identity the transverse coordinates are unchanged and the
logarithmic matrix is invertible over \(\Q\). In particular the discrepancy of \(t\), computed by its Jacobian
as a generically finite map, is \(t^*D-E\). The two expressions
for the canonical difference of \(\pi f=\rho t\) relative to
\(K_Y+\Gamma\) are \(R_f\) and \(t^*D-E+t^*D_\rho\), respectively.
This gives the second equality as divisors. A ray \(v\) has coefficient \(a'_v\)
in \(R_f\) with \(1+a'_v=\sum_i v_i(1+a_i)\). For the primitive ray \(v=e\,e_i\) on an original axis this recovers
\(1+a'_v=e(1+a_i)\), in agreement with \eqref{eq:ramification-test}.
The extra blowups do not change the pushed class by
\eqref{eq:pairing}, which only requires coefficients greater than \(-1\).

\subsection{Pushforward of boundary classes}\label{sec:bpush}

We use the cone pushforward of Borisov and Libgober
\cite[Thm.~4.8, formula~(10)]{bl}. We give the argument in ordinary singular homology with complex
coefficients, keeping track of the connected intersections. An identity
after restriction to coordinate neighbourhoods alone would not
determine a global homology class.

Let \(E=\bigcup E_j\) be the reduced boundary on \(M\). The cone
of a connected component \(Z\) of \(\bigcap_{j\in I} E_j\) has
coordinates \(u_j\), \(j\in I\). The face associated to \(I'\subset I\)
is labelled by the unique component of \(\bigcap_{j\in I'}E_j\)
containing \(Z\). In particular, different components of the same
intersection give distinct cones. Write \(\delta=(I,Z)\),
\(E_\delta=Z\), and \(i_\delta:Z\hookrightarrow M\). The zero cone
corresponds to \(M\).

A compatible polynomial \(P\) is a tuple \((P_\delta)\) whose face
restrictions agree. For \(\mathbf m\in\Z_{>0}^{I}\), define
\(b_{\delta,\mathbf m}\) to be \(\prod_{j\in I}u_j^{m_j}\) on cones
having \(\delta\) as a face and zero on all other cones. These
functions, including \(1\) for the empty support, form a basis.
Indeed, on a given cone each monomial has a unique support face,
and compatibility makes its coefficient the coefficient on that
face. Thus the coefficient of \(b_{\delta,\mathbf m}\) is taken
from \(P_\delta\) alone. Define the linear map \([\,\cdot\,]_M\) by
\[
 [b_{\delta,\mathbf m}]_M=(i_\delta)_*
 \left(\prod_{j\in I}c_1(\cO(E_j)|_Z)^{m_j-1}\cap[Z]\right),
 \qquad [1]_M=[M].
\]
This map need not be injective. Multiplication by a divisor variable
corresponds to intersection with the divisor. For a new branch this
follows by transverse intersection and summation over connected
components, and for a branch already present it is the
self-intersection formula. Define \([\,\cdot\,]_W\) similarly.
Formal series are treated degree by degree.

\begin{lemma}[Boundary pushforward]\label{l:push}
For a compatible polynomial \(P\) on \(M\), set on each base cone
with coordinates \(x_1,\ldots,x_k\)
\[
 (t_\#P)(x)=\sum_{\text{local covers}}\ \sum_{\dim C=k}
 \frac{\prod_i x_i}{\prod_{j=1}^k u_{j,C}}P_C(u_C).
\]
The inner sum runs over maximal cones of the covering subdivision and
\(u_{j,C}\) are the linear coordinates dual to their primitive generators
in \(N'\), evaluated on \(x\in N_\C\). Local covers are counted over
a general point of the indicated stratum. These expressions define
a compatible polynomial on \(W\) and satisfy
\begin{equation}\label{eq:global-push}
 t_*[P]_M=[t_\#P]_W\quad\text{in } H_*(W;\C),\qquad
 (\pi f)_*[P]_M=\rho_*[t_\#P]_W\quad\text{in }H_*(Y;\C).
\end{equation}
\end{lemma}

\begin{proof}
First the expression is polynomial. A possible internal pole corresponds
to a facet common to two cones. The transverse dual coordinates are
opposite since both bases are unimodular in the same lattice. The
remaining coordinates and the two polynomials agree on the facet, so
the residues cancel. If several facets have the same supporting hyperplane, we make
this cancellation for each adjacent pair at a general point of the
hyperplane. Each summand has at most a simple pole there. Boundary
denominators cancel against the numerator. Consequently the sum has
no polar divisor and is a polynomial.

On \(x_i=0\) only cones with a facet there survive. Write
\(N_0=\ker(\operatorname{pr}_i:N\to\Z)\). The transverse coordinate is
\(x_i/e\), with
\[
 e=[\Z:\operatorname{pr}_i N']=[N:N'+N_0].
\]
On making the \(i\)-th coordinate a unit, the image of the remaining
meridians is \((N_0+N')/N'\). Its index in \(H\) is \(e\). Thus the
factor \(e\) in the ratio counts precisely the connected covers obtained
on this face. Restriction commutes with the sum, including when
continuation permutes its terms. In fact the \(e\) smaller local
covers obtained this way all restrict to the same polynomial on
the given lifted face. Their strata lie in the same connected
intersection through the orbit for that face. This can be checked
in the toric chart, where the orbit for a face is a connected torus.
Continuation changes only the numbering of the summands.

Fix one connected closure \(E_\delta\). Its square-free monomial has
value \(\prod_{j\in\delta}u_j\) on each cone containing this particular
face and zero elsewhere. Let \(D_J\) denote the connected base
intersection determined by the smallest face containing its image.
On every adjacent base cone the pushforward polynomial vanishes on
each face omitting a member of \(J\). Hence it is divisible by
\(\prod_{i\in J}x_i\), and has degree \(\dim\delta\le |J|\).
For strict inequality it vanishes, as does the geometric pushforward
by dimension. For equality it is
\[
             \deg(E_\delta/D_J)\prod_{i\in J}x_i .
\]
Indeed restrict to the face \(J\) itself. Each occurrence of \(\delta\)
in a local cover contributes the displayed monomial once. It is a
full-dimensional cone in the normal slice, with orbit closure a single
point. These occurrences over a general point count exactly the degree,
including monodromy. To see the corresponding homology statement,
factor \(t i_\delta\) through \(j_J:D_J\hookrightarrow W\).
If \(\dim\delta<|J|\), the source fundamental class is above the
top degree of \(D_J\). Otherwise the induced map of connected
compact oriented manifolds of equal dimension has degree equal to
the number of these points. In the slice model each is a regular
point of the restricted map, with local degree \(+1\) in the complex
orientation. Thus in the equality case
\[
   t_*(i_\delta)_*[E_\delta]
       =\deg(E_\delta/D_J)(j_J)_*[D_J].
\]
The empty face gives \(t_\#1=|G|\).

For completeness, consider a monomial supported on \(\delta\)
with some exponent at least two. For that variable choose a rational linear combination of the base
divisors restricting on \(\delta\) to that variable. This is possible
by independence of the ray vectors. Indeed, writing \(m_{ij}\)
for the order of \(t^*D_i\) on \(E_j\), the columns
\((m_{ij})_i\), \(j\in\delta\), are precisely these vectors. For the
chosen \(j_0\) solve \(\sum_i b_i m_{ij}=\delta_{j,j_0}\) for
\(j\in\delta\). Thus \(t^*(\sum b_iD_i)-E_{j_0}\) involves only
components outside \(\delta\). Multiply the monomial with one copy
deleted by this pulled back linear form. The result is the original
monomial plus terms with strictly larger support, since the deleted
variable still occurs. The identical relation holds geometrically by
the divisor pullback formula and on the displayed expressions by
linearity over base polynomials. Induct on degree and, within a degree,
downwards on support size, using the projection formula. This proves
the first equality in \eqref{eq:global-push}. The second follows
by composition with \(\rho\).
\end{proof}

\subsection{The theta identity and the proof of the formula}
\begin{proof}[Proof of Theorem~\ref{t:mckay}]
Factor out \(c_z^d P_z(TW(-\log D))\), pulled back upstairs.
Downstairs the remaining collection is
\(\prod_i x_i F_{(1+a_i)z}(x_i)\) by the logarithmic tangent sequence
in \(K\)-theory. On a maximal cone \(C\) with basis \(v_j\) put
\(\lambda_j=z\sum_i(1+a_i)v_{ij}\), where \(v_{ij}\) is coordinate
\(i\) of \(v_j\). Before division by \(|G|\) the upstairs collection is
\[
 P_C=\sum_{g,h\in H}\prod_j
          u_{j,C}F_{\lambda_j}^{(\alpha_j,\beta_j)}(u_{j,C}).
\]
The angles are the fractional coordinates of lifts of \(g,h\) in the
basis \(v_j\). Superscripts given by angles use the convention of
\S\ref{sec:fixed}.

We justify the passage from \(G\) to \(H\) in this expression.
Over a small base polydisc label the connected local covers by
left cosets \(aH\in G/H\), using the left action on the fibre and
right multiplication for monodromy. Their normalized closures are
disjoint local components, and remain so after subdivision. An
element carrying \(aH\) to a different coset has no fixed point in
that component. The setwise stabilizer \(aHa^{-1}\) acts by torus
translations and fixes the closed orbit of each full-dimensional
cone in the normal slice. Thus the stabilizer there is exactly
\(aHa^{-1}\). On smaller faces the zero factors for moving omitted
coordinates impose the additional fixed point conditions.

More explicitly, let \(T_{aH}(g,h)\) denote a contribution on the
labelled cover, taken as zero unless both elements stabilize it.
For corresponding cones the conjugation rule gives
\[
\begin{aligned}
 \frac1{|G|}\sum_{gh=hg}\sum_{aH\in G/H}T_{aH}(g,h)
 &=\frac1{|G|}\sum_{aH\in G/H}\sum_{r,s\in H}
             T_{aH}(ara^{-1},asa^{-1})\\
 &=\frac1{|H|}\sum_{r,s\in H}T_H(r,s).
\end{aligned}
\]
Here \(H\) is abelian. If a pair stabilizes several covers it occurs
once for each of them, as required for the pushforward. This also
shows why no normality assumption on \(H\) in \(G\) is needed.
In the formula for \(P_C\) we use the unaveraged sum on one cover
and retain the global factor \(1/|G|\) until the end.

Take a common fixed component \(F\). Locally its equations set to zero
the coordinates with nonzero angle pair. Choose a general point of
\(F\) and the connected intersection of these moving branches there.
It is fixed throughout, since the action is the identity on a relatively
open subset. It is closed and has dimension \(\dim F\), hence equals
\(F\). This describes the component even at points where additional
branches meet it.

At each point of \(F\) the stabilizer acts trivially on the fibre of
the logarithmic tangent bundle. For clarity, the bundle identity used here can be proved without
a global resolution theorem for coherent analytic sheaves. For the
branches meeting \(F\), work on an \(A=\langle g,h\rangle\)-invariant
neighbourhood of \(F\) avoiding the other branches. Each of the
remaining branches is \(A\)-stable. The two surjections
\[
 TM\longrightarrow\bigoplus_j\cO_{E_j}(E_j)
 \longleftarrow\bigoplus_j\cO(E_j)
\]
have kernels \(TM(-\log E)\) and \(\bigoplus_j\cO\), respectively.
The first map takes normal components and the second restricts
sections. Their fibre product is locally free, as projection to
either source has locally free kernel and quotient. Comparing the
two exact sequences of bundles and restricting to \(F\) gives
\[
 [TM|_F]=[TM(-\log E)|_F]
          +\sum_j\bigl([\cO(E_j)|_F]-[1]\bigr)
              \quad\text{in }K^0_A(F).
\]
The subtracted lines have trivial character by invariance of the
canonical sections. This comparison takes place before restriction
of any quotient sheaf to \(F\). A fixed direction contributes \(uF_\lambda(u)\).
A moving direction contributes \(F_\lambda^\chi(u)\) on \(F\), and
the Gysin map supplies the missing factor \(u\). Its higher powers
are precisely the self-intersections used in Lemma~\ref{l:push}.
On a face, setting omitted variables to zero kills exactly the terms
moving an omitted coordinate. The remaining pairs belong to the face
stabilizer and the omitted factors equal one. Conjugation merely
reindexes the sum. This identifies the global collection.

By \cite[Lemma~8.1]{bl}, with linear function
\(v\mapsto z\sum_i(1+a_i)v_i\),
\[
 \sum_{\dim C=k}\sum_{g,h\in H}
       \prod_j F_{\lambda_j}^{(\alpha_j,\beta_j)}(u_{j,C})
     =|H|\prod_iF_{(1+a_i)z}(x_i).
\]
This is an identity of meromorphic functions of linear variables and
applies before truncation. Lemma~\ref{l:push} multiplies it by
\(\prod_i x_i\) and sums over the local covers.
Equivalently, the scalar multiplying the downstairs collection is
\[
                  \frac{1}{|G|}\,\frac{|G|}{|H|}\,|H|=1.
\]
Restoring the common factor by the projection formula gives
\(t_*\EL_{\mathrm{orb}}(M,R_f,G)=\EL(W,D_\rho)\).
Push to \(Y\) and use Corollary~\ref{c:eqmod}.
\end{proof}

\begin{example}[A sublattice of index two]\label{e:two}
The quotient of \(\C^2\) by \((u,v)\mapsto(-u,-v)\) has coordinates
\(x_1=u^2,x_2=v^2,w=uv\), with \(w^2=x_1x_2\). Projection to
\((x_1,x_2)\) makes this quotient a double cover of the plane.
This last projection is the finite map used in the cone computation.
The two meridians both change the sign of \(w\), so its covering
lattice is \(N'=\{(a,b):a+b\equiv0\bmod 2\}\) in \(\Z^2\). Subdivision at
\((1,1)\) gives bases \(((2,0),(1,1))\) and \(((0,2),(1,1))\).
With variables \(x,y\) on the base, the dual coordinates are
\(((x-y)/2,y)\) and \(((y-x)/2,x)\). Only the first coordinate in
each pair carries the nontrivial character. For the square of the
divisor of the middle ray the pushforward rule gives
\[
             xy\left(\frac{2y}{x-y}+\frac{2x}{y-x}\right)=-2xy .
\]
Here \(x,y\) are formal divisor variables. The coefficient \(-2\)
agrees with the degree of the normal bundle of the exceptional curve
in the minimal resolution, the zero section of
\(\cO_{\PP^1}(-2)\). The local computation records the coefficient
before passing to ordinary homology of a compact ambient space. With \(\lambda,\mu\) the values of the linear function
on the base axes, the theta identity reads
\[
 \sum_{\chi\in\{0,1/2\}^2}
 \left(F_{2\lambda}^{\chi}((x-y)/2)F_{\lambda+\mu}(y)
       +F_{2\mu}^\chi((y-x)/2)F_{\lambda+\mu}(x)\right)
          =2F_\lambda(x)F_\mu(y).
\]
The factor two is the local covering degree.
\end{example}

\begin{example}[The double cover of a line]\label{ex:linecheck}
We check both homological degrees of Theorem~\ref{t:mckay} directly.
Let \(X=\PP^1\), let the involution act by \(w\mapsto-w\), and
identify \(Y\) with \(\PP^1\) by \(\pi(w)=w^2\). The identity
resolves the quotient pair, with
\(\Gamma=\tfrac12([0]+[\infty])\). In particular both discrepancies
are \(-1/2\), as in \eqref{eq:ramification-test} with \(e=2\).
Write
\[
 F_\lambda(x)=x^{-1}+b_\lambda+O(x),\qquad
 b_\lambda=\frac{\theta'(-\lambda)}{2\pi i\,\theta(-\lambda)} .
\]
Since \(c_1(TY)\) has degree two and
\(B_{-1/2}(x)=1+(b_{z/2}-b_z)x+O(x^2)\), the quotient side is
\[
             \EL(Y,-\Gamma)=c_z[Y]+2c_z b_{z/2}[\mathrm{pt}].
\]
On the covering side the identity pair contributes
\(\tfrac12 c_z(2[Y]+2b_z[\mathrm{pt}])\) after pushforward.
Each of the three other pairs fixes both points, and its tangent
angles there are the same at the two points. With
\(A_2=\{0,\tfrac12\}^2\), the entire left hand side is therefore
\[
 c_z[Y]+c_z\left(b_z+
   \sum_{\chi\in A_2\setminus\{(0,0)\}}F_z^\chi(0)\right)[\mathrm{pt}].
\]
For a direct verification of the remaining coefficient, consider
\[
 D(x)=\sum_{\chi\in A_2}F_z^\chi(x/2)-2F_{z/2}(x).
\]
Translation by \(2\pi i\) permutes the first angles, and translation
by \(2\pi i\tau\) permutes the second angles with multiplier
\(e^{\pi iz}\). The second term has exactly these multipliers.
The only possible pole modulo periods is at zero, where the
residues cancel. Thus \(D\) is entire and \(2\pi i\)-periodic.
In its Laurent expansion in \(e^x\), the coefficient of \(e^{mx}\)
is annihilated by \(q^m-e^{\pi iz}\). For generic \(z\) all
coefficients vanish, hence \(D=0\) meromorphically. The constant
Laurent term at \(x=0\) gives
\[
 b_z+\sum_{\chi\ne(0,0)}F_z^\chi(0)=2b_{z/2}.
\]
This checks the class for the full theta series, independently of
the cone pushforward formula.
\end{example}

\section{Orbifold family indices and the relative DMVV formula}\label{sec:quot}
\subsection{Orbifold family indices}
Let \(p:X\to B\) be as in Theorem~\ref{th:quotient}, of relative
dimension \(d\), and write \(s:X/G\to B\). The fixed manifolds in
\eqref{eq:twisted} are smooth by local linearization. Averaging a
tangent lift over \(\langle h\rangle\) proves that \(p_h\) is a
submersion and identifies \(V_0\) with \(T_{X^h/B}\). The same
argument applies to the simultaneous fixed manifolds of commuting
elements.

If \(2|G|\mid N\), each sector before projection is a series
in \(q^{1/N}\). After projection one has
\[
        \cI_G(X/B)\in K^0_{\mathrm{top}}(B)[y^{1/N},y^{-1/N}][[q]].
\]
Indeed \(h\) acts on the coefficient of \(q^\nu\) by
\(e^{-2\pi i\nu}\). With inverse pullback on sections, a dual copy of
\(V_\beta\) contributes \(e^{-2\pi i\beta}\), and a primal copy
\(e^{2\pi i\beta}\). These are the phases of the exponents \(k-1+\beta\)
and \(k-\beta\). The fixed exterior power has phase one. Since \(h\)
acts trivially on \(X^h\), the same scalar acts on the index.
As \(h\in C_G(h)\), every nonintegral \(q\)-degree disappears. This
argument is integral. Fractional powers of \(y\) may remain.

\begin{proposition}\label{p:index}
On any log resolution of the quotient pair one has
\begin{equation}\label{eq:chow}
 \bigl(Q_z(TB)\ch\cI_G(X/B)\bigr)\cap[B]=(s\rho)_*\EL(W,D_\rho).
\end{equation}
The left side is understood as a Fourier expansion.
\end{proposition}
\begin{proof}
For \(g\in C_G(h)\) let \(F\) run over the components of \(X^{g,h}\).
Write \(p_F=p|_F\), \(N_F=N_{F/X^h}\), and let \(\ch_g\) weight each
eigenbundle by its eigenvalue before taking the Chern character.
The equivariant families index formula gives
\begin{equation}\label{eq:lrr}
 \ch_g\bigl((p_h)_!\cV_h\bigr)=\sum_F(p_F)_*
 \left(\Td(T_{F/B})\frac{\ch_g(\cV_h|_F)}
              {\ch_g(\Lambda_{-1}N_F^\vee)}\right).
\end{equation}
Here is the localization argument with the complex orientation.
Restrict to \(\langle g\rangle\) and localize at evaluation at \(g\)
\cite{segal}. The fixed inclusion \(i\) has
\(i^*i_!(u)=u\Lambda_{-1}N_F^\vee\). Its exterior factor is invertible
there, since all eigenvalues on \(N_F\) differ from one. Apply the
functorial complex pushforward to the localized inverse of restriction,
then apply ordinary families Riemann--Roch \cite{as} to each
eigensummand on \(F\). The vertical Dolbeault symbol is the complex Thom symbol,
so the equivariant families index identifies its analytic index
with this pushforward. The localization takes place after complexifying
the representation ring. The coefficientwise average recovers the
Chern character of the invariant summand. Compare the equivariant family formula in
\cite{liuma}.

Let \(x\) be a simultaneous vertical Chern root with eigenangles
\((\alpha,\beta)\) for \((g,h)\), and put \(v=x/(2\pi i)+\alpha-\tau\beta\).
Its factor on the right of \eqref{eq:lrr} is
\begin{equation}\label{eq:root}
 R_z(x;\alpha,\beta)=
 \begin{cases}
    Q_z(x),&(\alpha,\beta)=(0,0),\\
    y^\beta\,\theta(v-z)/\theta(v),&(\alpha,\beta)\ne(0,0).
 \end{cases}
\end{equation}
Indeed, put \(u=e^{-x-2\pi i\alpha}\). When \(\beta>0\),
\eqref{eq:twisted} and the theta product give
\[
 y^{\beta-1/2}
 \prod_{k\ge1}
 \frac{(1-yu q^{k-1+\beta})(1-y^{-1}u^{-1}q^{k-\beta})}
      {(1-u q^{k-1+\beta})(1-u^{-1}q^{k-\beta})}
       = y^\beta\frac{\theta(v-z)}{\theta(v)} .
\]
For instance, for \(\beta=1/2\) we have \(e^{-2\pi i v}=u q^{1/2}\).
In the Jacobi product the initial factor and the factors in
\(e^{-2\pi i v}q^k\) combine into the sequence \(u q^{k-1/2}\)
for \(k\ge1\). The factors in \(e^{2\pi i v}q^k\) give
\(u^{-1}q^{k-1/2}\). The prefactor \(y^{-1/2}\) of the theta
quotient cancels \(y^{1/2}\). This also checks the convention
for the sign of the second angle.
For \(\beta=0\) the denominator \(1-u\) comes from \(N_F\) if
\(\alpha\ne0\). At \(\alpha=\beta=0\) the Todd factor supplies
\(x/(1-e^{-x})\).
Thus \eqref{eq:root} equals \(c_zP_z^\chi(x)\).
Multiplication by \(Q_z(TB)\) adds the horizontal roots. Averaging over
centralizers converts the sum to \(|G|^{-1}\sum_{gh=hg}\), giving
\(p_*\EL_{\mathrm{orb}}(X,G)\). Apply Theorem~\ref{t:mckay}.
\end{proof}
\begin{proof}[Proof of Theorem~\ref{th:quotient}]
On a common resolution the right sides of \eqref{eq:chow} agree.
Cancel \(Q_z(TB)\), whose constant in cohomological degree is
\(c_z^{\dim B}\), after Poincar\'e duality. Expand with a common
denominator \(N\) and compare Laurent polynomials in \(y^{1/N}\)
coefficientwise in \(q\). The rational topological Chern character is
injective.
\end{proof}

\begin{remark}[Fixed loci and strata]\label{r:fixed}
Write \(v_I=s\rho\iota_I:D_I\to B\). Multiplying \eqref{eq:chow}
by \(y^{\dim X/2}\) and using \eqref{eq:cusp} at \(q=0\) gives
\begin{equation}\label{eq:fixedstrata}
\begin{aligned}
 &\Lambda_{-y}\Omega_B^1
   \sum_{[h]}\Bigl((p_h)_!
       \bigl(y^{a_h}\Lambda_{-y}\Omega^1_{X^h/B}\bigr)\Bigr)^{C_G(h)}
 \\[-2pt]
 &\hspace{18mm}=\sum_I(v_I)_!\bigl(\Lambda_{-y}\Omega^1_{D_I}\bigr)
                         \prod_{i\in I}\bigl(w_{a_i}(y)-1\bigr).
\end{aligned}
\end{equation}
Here we extend scalars to \(\Q(y^{1/N})\), enlarging \(N\) for the
discrepancies. The \(v_I\) need not be submersions. Their topological
complex Gysin maps have Riemann--Roch factor
\(\Td(TD_I)/v_I^*\Td(TB)\) by the Thom isomorphism, so the common
Todd factor cancels. For a cyclic rotation of \(\PP^1\) of order \(e\)
the following scalar identity illustrates the weights at the cusp.
It is only a specialization of \eqref{eq:fixedstrata}. For a direct
comparison of the full classes when \(e=2\), see
Example~\ref{ex:linecheck}. We have
\[
        1+y+2\sum_{j=1}^{e-1}y^{j/e}
         =1+y+2\left(\frac{1-y}{1-y^{1/e}}-1\right).
\]
\end{remark}

\subsection{The symmetric group action on fibre powers}\label{sec:hilbert}
Let \(S\to B\) be a surface family as in Theorem~\ref{th:hilbert}.
Write \(S_B^n\) for the fibre power, \(S_B^{(n)}\) for its symmetric
quotient and \(S_B^{[0]}=B\). For bundles let
\(\sigma_t(E)=\sum_{b\ge0}t^b\Sym^b E\). Extend to differences by
division, so \(\sigma_t(-E)=\Lambda_{-t}E\).

Each cycle of \(h\in\mathfrak S_n\) gives one factor \(S\) in the
fixed locus. On the diagonal of an \(r\)-cycle, the vertical tangent
bundle is the tensor product of \(T_{S/B}\) with the regular
representation of the cyclic group. Hence
\[
 V_{j/r}\cong T_{S/B}\quad(0\le j<r),\qquad
 a_{\mathrm{cycle}}=2\sum_{j=0}^{r-1}j/r=r-1 .
\]
The prefactor in \eqref{eq:twisted} is \(y^{r-1-r}=y^{-1}\). The
positive exponents on the dual bundles run once through
\(1/r,2/r,\ldots\), and the same holds for the ordinary bundles.
The series on this factor is \(\cV(T_{S/B})\) with \(q\) replaced
by \(q^{1/r}\).
For \(0<\beta<1\) the two phases are
\[
 e^{-2\pi i\beta}=e^{-2\pi i(k-1+\beta)},\qquad
      e^{2\pi i\beta}=e^{-2\pi i(k-\beta)}.
\]
The factors with \(\beta=0\) have phase one. The coefficient
of \(q^{j/r}\) therefore has eigenvalue \(e^{-2\pi ij/r}\). Taking
cyclic invariants leaves
\begin{equation}\label{eq:cycle}
                A_r=\sum_{m,\ell}c(rm,\ell)q^m y^\ell .
\end{equation}

If \(h\) has \(b_r\) cycles of length \(r\), its centralizer
is \(\prod_r(C_r^{b_r}\rtimes\mathfrak S_{b_r})\), with \(C_r\)
cyclic of order \(r\). The cyclic factors act independently, leaving a copy of \(A_r\)
for each cycle of length \(r\).
For \(b\) equal cycles the graded tensor power of the index gives the
equivariant index on the fibre power \cite{power}. Here is a direct
verification that also allows jumping cohomology dimensions.

Use graded bundles, with exterior degree contributing to parity.
For a homogeneous bundle let \(D^+\) be the even-to-odd operator of
the vertical Dolbeault complex plus its adjoint. Choose finitely many
smooth families of odd sections spanning its cokernels fibrewise.
Local surjectivity after stabilization, cutoffs and compactness give such
sections. Include all their translates under the finite group.
With the resulting equivariant map \(J:U\to\mathcal H^-\) from an
auxiliary bundle, \((D^+,J)\) is surjective with kernel bundle \(K\).
Add \(U\) in both parities and use the path
\[
 T_s=\begin{pmatrix}D^+&sJ\\0&(1-s)1_U\end{pmatrix},\qquad
 \mathcal D_s=\begin{pmatrix}0&T_s^*\\ T_s&0\end{pmatrix},
                   \qquad 0\le s\le1 .
\]
At zero the auxiliary summand is invertible. At one the graded kernel
is \(K\oplus U[1]\), where \([1]\) here denotes odd parity.

For product metrics the operator on the fibre power is the graded sum.
Use the same path in all equal factors. Its squared graded sum is the
sum of the squares, so at zero each summand containing an auxiliary
invertible factor has a spectral gap. At one the graded kernel is the
tensor power of \(K\oplus U[1]\). The enlarged tensor space is a finite
sum of section spaces on smaller fibre powers with auxiliary factors.
The uncoupled sums are elliptic on those products, and the couplings
are bounded on fibrewise \(L^2\), continuously in local Sobolev
trivializations. This gives a Fredholm homotopy compatible with the
graded permutations. Work coefficientwise and take cyclic invariants
by averaging.

The stabilization can be made on a finite sum of homogeneous
pieces by treating each piece separately. On the tensor product
permutations act by the graded symmetry. Interchanging two blocks
of exterior factors of degrees \(i,j\) gives \((-1)^{ij}\), and
permuting Dolbeault degrees \(a,b\) gives \((-1)^{ab}\). In particular
a transposition on two copies of the same term acts by the ordinary
flip times \((-1)^{i+a}\). Equivalently one may first group exterior
and Dolbeault factors using the Koszul interchange isomorphism.

A homogeneous summand \(Eq^my^\ell\) of even parity contributes
\(\sigma_t(E)\) and one of odd parity contributes \(\Lambda_{-t}E\),
where \(t=p^rq^my^\ell\). The parity is the sum of exterior and
Dolbeault parities. For a mixture of summands, taking invariants of
the induced representation amounts to taking invariants of each block
of equal summands. Consequently, already integrally,
\[
 \sum_{n\ge0}p^n\cI_{\mathfrak S_n}(S_B^n/B)
   =\prod_{r\ge1,\,m\ge0,\,\ell\in\Z}
           \sigma_{p^r q^m y^\ell}\bigl(c(rm,\ell)\bigr).
\]
Each coefficient uses finitely many factors.

\subsection{Relative Douady spaces of points and the DMVV formula}
\begin{proof}[Proof of Theorem~\ref{th:hilbert}]
Around a cycle \(\sum_i m_i x_i\) take disjoint relative coordinate
charts \(U\times D_i\) over the same open set in \(B\), with \(D_i\)
open balls in \(\C^2\). Over the cycles of the indicated lengths in
these charts use the map
\[
 1_U\times\prod_i\bigl(\operatorname{Hilb}^{m_i}(D_i)
                               \longrightarrow\Sym^{m_i}(D_i)\bigr).
\]
Each factor is the restriction of the analytified plane Hilbert--Chow
map to cycles supported in \(D_i\). These charts represent the analytic
families of finite flat subspaces there. Locally on the parameter
space the finite flat algebra has a basis of monomials in the two
coordinates, by generation on the finite fibre and Nakayama's lemma.
Multiplication by the coordinates gives commuting holomorphic matrices
with cyclic vector \(1\), the ordinary basis charts of the plane Hilbert
scheme. Conversely these matrices give the finite family, with holomorphic
functions acting by the local holomorphic functional calculus.
Disjoint supports split a family uniquely after shrinking. Changes of
relative coordinates therefore induce holomorphic transition maps
satisfying the cocycle condition.

The glued map is proper since this is local on its target and the plane
map is proper. Its target is compact. Smoothness over \(B\) follows
from \cite{fogarty} on the plane, and the distinct-point locus is dense
in every fibre and connected. The diagonals have codimension two.
A transposition of two blocks of two vertical coordinates has
determinant \((-1)^{2\cdot2}=1\). Thus a product of plane volume
forms descends on the distinct-point locus and generates the
reflexive canonical sheaf of its symmetric quotient, by normality
and the codimension of the diagonals. On the Hilbert scheme the
sum of the plane symplectic forms extends nondegenerately
\cite{beauville,nakajima}. Its divided top power gives a nowhere
vanishing form agreeing with the pullback of the product volume
form over distinct points.

Taking the product over the disjoint charts and wedging with a
base volume form gives local generators upstairs and downstairs.
For these choices their ratio on the common open set is one and
hence extends as one. Changing either generator multiplies the
ratio by a holomorphic unit or its pullback. In particular the
relative canonical difference has order zero on every exceptional
prime. This construction uses no global symplectic form on the
fibres.

The quotient pair of the fibre power is \((S_B^{(n)},0)\).
Resolve further if needed and apply Theorem~\ref{th:quotient} to
the permutation action on \(S_B^n\) and the trivial group
\(\{1\}\) acting on \(S_B^{[n]}\).
This identifies their indices over \(\Q\) for \(n\ge1\).
The constant terms are both one.
\end{proof}

\begin{example}\label{e:adams}
Write \(A=\cI(S/B)\) and let the Adams operation
\(\psi^2\) act also by \(q\mapsto q^2,\ y\mapsto y^2\).
The two partitions of \(2\) give
\[
 \cI(S_B^{[2]}/B)=
       \tfrac12\bigl(A^2+\psi^2 A\bigr)
                       +\sum_{m,\ell}c(2m,\ell)q^m y^\ell .
\]
For a single K3 surface, putting \(y=1\) gives
\((24^2+24)/2+24=324\).
For a family the degree-four component need not vanish. Let \(B=\PP^2\),
\(L=\cO_B(1)\), \(V=\cO_B\oplus L\), and take
\(S=\PP_B(V)\times\PP^1\). Put
\(U=\End(V)-1=1+L+L^\vee\) in \(K^0_{\mathrm{top}}(B)\). For \(v:S\to B\)
and \(T=T_{S/B}\) the Euler sequences give
\[
           v_!\cO_S=1,\qquad v_!T=U+3,\qquad v_!\det T=3U .
\]
These are \(c(0,-1),-c(1,-2),c(2,-3)\), respectively. Indeed the
lowest powers of \(y\) in orders \(1,q,q^2\) in \eqref{eq:familyK}
come from \(y^{-1}\Lambda_{-y^{-1}q}T\). Thus
\[
   [q y^{-3}]\,\cI(S_B^{[2]}/B)
       =c(0,-1)c(1,-2)+c(2,-3)=2U-3 .
\]
Here the Adams term has no odd \(q\)-powers. With \(h=c_1(L)\),
\[
       \ch(2U-3)=2(1+e^h+e^{-h})-3=3+2h^2.
\]
Restriction to any fibre retains just the rank \(3\).
\end{example}

\begin{corollary}[Crepant quotients]\label{c:wreath}
Let \(X\to B\) be another surface family as in Theorem~\ref{th:hilbert}. Let a finite
group \(G\) act over \(B\), freely outside a subset of codimension at
least two. Suppose \(S\to Y=X/G\) is a proper bimeromorphic crepant
resolution over \(B\). Then
\[
 \cI_{G\wr\mathfrak S_n}(X_B^n/B)=\cI(S_B^{[n]}/B)
                       \quad\text{in rational topological \(K\)-theory}.
\]
In Theorem~\ref{th:hilbert} one may take \(c(m,\ell)\) from \(\cI_G(X/B)\).
\end{corollary}
\begin{proof}
The quotient by \(G^n\) is \(Y_B^n\) by independent averaging on the
factors. Locally this follows also by linearizing the stabilizer in
relative coordinates, averaging the vertical coordinates and retaining
the base coordinates. Thus near each of its points \(Y\) is locally a product over \(B\) with
a surface quotient. The product quotient is unramified in codimension one by the
hypothesis. The same holds for permutations because the diagonals
have codimension two. In the smooth free locus, a permutation
\(\sigma\) of the surface factors acts on ordered products of the
relative top forms with sign \((\operatorname{sgn}\sigma)^2=1\).
The base volume form occurs just once. These comparisons extend
to reflexive powers across the remaining codimension two loci.
For \(Z=S,Y\) and \(v:Z_B^n\to B\),
\[
       K_{Z_B^n}=\sum_j\operatorname{pr}_j^*K_Z-(n-1)v^*K_B
\]
in the sense of reflexive powers, by restriction to the smooth free
locus and normality. The induced map on fibre powers is proper and bimeromorphic:
over the open set where the resolution is an isomorphism in every
factor it is an isomorphism, and the complement is a finite union
of proper analytic subsets by submersivity on the source. The
relative canonical difference is the sum of the pullbacks of the
difference on \(S\), hence vanishes. The relative canonical difference on the symmetric powers
pulls back to zero under the finite quotient of \(S_B^n\), hence is
zero. Compose with Hilbert--Chow and use Theorem~\ref{th:quotient},
also for \(n=1\).
\end{proof}

\section{Algebraic refinements}\label{sec:alg}
Suppose now that the families are smooth projective morphisms of
smooth connected projective varieties over \(\C\), the actions are
algebraic and the common log resolution in Theorem~\ref{th:quotient}
is algebraic. Use \(K_0\) for algebraic \(K\)-theory and \(p_!\)
for the alternating sum of higher direct images. On a smooth projective
base this defines a virtual vector bundle. Use these conventions in
\eqref{eq:familyK}, \eqref{eq:twisted} and \eqref{eq:family}.

\begin{theorem}[Algebraic forms of Theorems D and E]\label{th:algebraic}
Under these hypotheses the equality in Theorem~\ref{th:quotient} holds
coefficientwise in \(K_0(B)\otimes\Q\). For a surface family with
connected fibres one has
\[
 \sum_{n\ge0}p^n\cI(S_B^{[n]}/B)=
     \prod_{r\ge1,\,m\ge0,\,\ell\in\Z}\sigma_{p^r q^m y^\ell}
        \bigl(c(rm,\ell)\bigr)
       \quad\text{in }(K_0(B)\otimes\Q)[y^{\pm1}][[p,q]],
\]
where \(S_B^{[n]}\) denotes the relative Hilbert scheme of \(n\) points.
Corollary~\ref{c:wreath} holds with the same coefficients.
\end{theorem}

\begin{proof}
Return to \eqref{eq:lrr}, now using algebraic Lefschetz--Riemann--Roch
\cite{bfq} for \(g\) on \(X^h\). The factor \(\Td(TB)\) cancels by
the projection formula. The calculation \eqref{eq:root} gives the image
of the Chow-valued orbifold elliptic class after multiplication by
\(Q_z(TB)\) and capping with \([B]\).

To specify the target of the comparison, write \(A_*(Z)=\CH_*(Z)\)
for cycles modulo rational equivalence. Borisov and Libgober
\cite[Defs.~3.2, 3.6 and Thms.~3.5, 3.7]{bl} define the orbifold
elliptic class in \(A_*(Z)\) with meromorphic coefficients and
establish independence of the resolution in that group. Their
quotient theorem \cite[Thm.~5.3]{bl}, applied to \((X,0,G)\), gives
\[
 \pi_*\EL_{\mathrm{orb}}^{\mathrm{CH}}(X,G)
     =\rho_*\EL^{\mathrm{CH}}(W,D_\rho)
          \quad\text{in }\CH_*(Y)\otimes_\Z\cM .
\]
Here the superscript indicates evaluation of the characteristic
series in Chow groups. Both sides are defined even though \(Y\)
can be singular. Applying \(s_*\) and using \(p=s\pi\) yields
\[
 Q_z(TB)\ch\cI_G(X/B)\cap[B]=(s\rho)_*\EL^{\mathrm{CH}}(W,D_\rho)
                         \quad\text{in }\CH_*(B)\otimes_\Z\cM .
\]
This argument does not require injectivity of a cycle class map.
Here the boundary on the resolution in \cite{bl} is \(-D_\rho\).
For the two quotient pairs the right hand sides agree on the common
resolution. Cap product
identifies the Chow ring with the Chow group, and \(Q_z(TB)\) is
invertible. For coefficient comparison only finitely many monomials
in the eigenbundle Chern classes on each fixed component contribute,
by codimension. Their pushforwards multiplied by the finitely many
base monomials from the inverse factor span a finite-dimensional space
over \(\Q\). Thus even when the Chow group is infinite-dimensional,
comparison in \(q\) and \(y^{1/N}\) is valid. Finish by the isomorphism
\[
      \ch:K_0(B)\otimes\Q\xrightarrow{\ \sim\ }\CH^*(B)\otimes\Q
\]
of \cite[Ch.~15]{fulton}. The same proof gives \eqref{eq:fixedstrata}
by Grothendieck--Riemann--Roch for the maps \(v_I\).

For the product use \eqref{eq:cycle} and replace the analytic argument
for tensor powers by flat base change and the projection formula.
For \(v:S\to B\) and \(v_b:S_B^b\to B\) these give
\[
    R(v_b)_*(E^{\boxtimes_B b})\simeq(Rv_*E)^{\otimes_B^{\mathbf L} b}.
\]
The isomorphism is the external product and respects graded permutations.
Represent each perfect direct image by a bounded complex of vector
bundles. Taking invariants is exact by averaging, so one may take the
alternating sum on its terms. A transposition of equal terms of exterior
degree \(i\) and complex degree \(a\) has sign \((-1)^{i+a}\).
This gives exactly the symmetric and exterior series of
\S\ref{sec:hilbert}. The relative Hilbert scheme is projective over \(B\)
and Hilbert--Chow is crepant by the same local argument. Apply the
algebraic comparison just proved. The proof for wreath products then
carries over, using flatness of the quotient over \(B\) by the averaging
summand.
\end{proof}

The index identity for the symmetric group action on fibre powers
in \S\ref{sec:hilbert} holds integrally in both theories. The comparisons by
Chern characters in Theorems~\ref{th:quotient}, \ref{th:hilbert}
and~\ref{th:algebraic} determine each difference only up to torsion
in its respective \(K\)-group. If that group is torsion-free, the
corresponding identity holds integrally. The following example
illustrates a separate loss of information under topological realization.

\begin{example}[A coefficient in \(\operatorname{Pic}^0\)]\label{e:picard}
Take \(B\) to be an elliptic curve and \(L\in\operatorname{Pic}^0(B)\)
of infinite order. Use the two small resolutions of
Example~\ref{e:flop} with \(S=B\), \(U=\cO^2\), \(V=\cO\oplus L\).
Write \(p_\pm:X_\pm\to B\). The fibres have dimension three. To first
order \eqref{eq:familyK} gives, for a rank-three bundle \(T\),
\[
 \cV(T)=y^{-3/2}\Lambda_{-y}T^\vee
      \bigl(1+q((1-y)T^\vee+(1-y^{-1})T)+O(q^2)\bigr).
\]
Only the summand \(-q y^{-1}T\) and the constant term of
\(\Lambda_{-y}T^\vee\) contribute to \(qy^{-5/2}\). Thus
\([q y^{-5/2}]\cI(X_\pm/B)=-(p_\pm)_!T_{X_\pm/B}\).

For \(X_+\) write \(p_+=\pi b\), with
\(b:\PP(W)\to\PP(V)\) and \(W=\cO\oplus(\ell\otimes\pi^*U^\vee)\).
The relative Euler sequence gives
\(b_!T_b=\End(W)-1\), and similarly for \(\pi\). In fact
\(0\to\cO\to\cO(1)\otimes b^*W\to T_b\to0\) and
\(b_!\cO(1)=W^\vee\).
Since \(\pi_!\ell=0\) and \(\pi_!\ell^\vee=V^\vee\),
\begin{align*}
 (p_+)_!T_{X_+/B}
 &=\pi_!\bigl(\End(W)-1\bigr)+\End(V)-1\\
 &=\End(U)+\End(V)-1+U\otimes V^\vee .
\end{align*}
Interchanging \(V\) and \(U^\vee\) leaves this expression fixed. We obtain
\[
       [q y^{-5/2}]\cI(X_\pm/B)=-7[\cO]-[L]-3[L^\vee].
\]
The class has rank \(-11\) and determinant \(L^2\). Compare this
family with the one obtained by setting \(L=\cO\). Both coefficients
map to \(-11[\cO]\) in \(K^0_{\mathrm{top}}(B)\). Their difference
has algebraic determinant of infinite order and hence survives in
\(K_0(B)\otimes\Q\).
\end{example}

\phantomsection
\medskip
\noindent\begin{minipage}{\linewidth}
\small\raggedright
\textsc{Fei Han}\\
Department of Mathematics, National University of Singapore, Singapore 119076\\
\textit{Email address:} \href{mailto:mathanf@nus.edu.sg}{\texttt{mathanf@nus.edu.sg}}

\medskip
\textsc{Kefeng Liu}\\
Mathematical Sciences Research Center, Chongqing University of Technology,\\
Chongqing 400054, China\\
\textit{Email address:} \href{mailto:kefengliu@cqut.edu.cn}{\texttt{kefengliu@cqut.edu.cn}}
\end{minipage}

\end{document}